\documentclass{amsart}
\usepackage{mathtools}
\usepackage{mathdots}
\usepackage{amssymb}
\usepackage[colorlinks=true,allcolors=blue]{hyperref}
\usepackage[initials,alphabetic,msc-links]{amsrefs}

\usepackage{array,ragged2e}
\usepackage{graphicx}
\usepackage{calc}
\usepackage{etoolbox}
\usepackage{tikz}
\usetikzlibrary{calc}
\usetikzlibrary{matrix}

\usepackage{microtype}

\allowdisplaybreaks

\newtheorem{conjecture}{Conjecture}

\newtheorem{theorem}{Theorem}
\newtheorem{lemma}[theorem]{Lemma}
\newtheorem{proposition}[theorem]{Proposition}
\newtheorem{corollary}[theorem]{Corollary}
\theoremstyle{remark}
\newtheorem*{remark}{Remark}
\newtheorem{claim}[theorem]{Claim}
\theoremstyle{definition}
\newtheorem{definition}[theorem]{Definition}

\newcommand{\R}{\mathbb{R}}
\newcommand{\Z}{\mathbb{Z}}
\newcommand{\N}{\mathbb{N}}
\renewcommand{\L}{\mathcal{L}}

\makeatletter
\newcommand*\rel@kern[1]{\kern#1\dimexpr\macc@kerna}
\newcommand*\macc@hijack[2]{
  \begingroup
  \let\mathaccent#1%
  \macc@depth\@ne
  \let\math@bgroup\@empty
  \let\math@egroup\macc@set@skewchar
  \mathsurround\z@ \frozen@everymath{\mathgroup\macc@group\relax}%
  \macc@set@skewchar\relax
  \let\mathaccentV\macc@nested@a
  \macc@nested@a\relax111{#2}%
  \endgroup}
\newcommand*\wb@build[2]{%
  \rel@kern{0.8}%
  \overline{\rel@kern{-0.8}\macc@nucleus\rel@kern{0.2}}%
  \rel@kern{-0.2}}
\newcommand*\wub@build[2]{%
  \rel@kern{-0.2}%
  \underline{\rel@kern{0.2}\macc@nucleus\rel@kern{-0.8}}%
  \rel@kern{0.8}}
\newcommand*\widebar[1]{\macc@hijack\wb@build{#1}}
\newcommand*\wideunderbar[1]{\macc@hijack\wub@build{#1}}
\newcommand*\mob@sc[2]{\dimexpr#2*\number\dimexpr\fontdimen5#1\tw@\relax
                                /\number\dimexpr\fontdimen5\textfont\tw@\relax\relax}
\newcommand*\mob@sup[1]{\if\relax\detokenize{#1}\relax\else^{#1}\fi}
\newcommand*\mub@sub[1]{\if\relax\detokenize{#1}\relax\else_{#1}\fi}
\newcommand*\mob@do[3]{%
  {\overbracket [\mob@sc{#1}{0.4pt}][\mob@sc{#1}{0.333333ex}]{\macc@style#3}\mob@sup{#2}}}
\newcommand*\mub@do[3]{%
  {\underbracket[\mob@sc{#1}{0.4pt}][\mob@sc{#1}{0.333333ex}]{\macc@style#3}\mub@sub{#2}}}
\newcommand*\mob@fsel{%
  \ifx\macc@style\scriptstyle \scriptfont
  \else\ifx\macc@style\scriptscriptstyle \scriptscriptfont
  \else \textfont \fi\fi}
\newcommand{\myoverbracket}[2][]{%
  \def\mob@build##1##2{%
    \rel@kern{0.8}%
    \mob@do\mob@fsel{#1}{\rel@kern{-0.8}\macc@nucleus\rel@kern{0.2}}%
    \rel@kern{-0.2}}%
  \macc@hijack\mob@build{#2}}
\newcommand{\myunderbracket}[2][]{%
  \def\mub@build##1##2{%
    \rel@kern{-0.2}%
    \mub@do\mob@fsel{#1}{\rel@kern{0.2}\macc@nucleus\rel@kern{-0.8}}%
    \rel@kern{0.8}}%
  \macc@hijack\mub@build{#2}}
\makeatother

\makeatletter
\newsavebox\uwa@body
\newsavebox\uwa@acc
\newcommand*\uwa@[4]{%
  \sbox\uwa@body{$\m@th#1{#4}$}%
  \sbox\uwa@acc{$\m@th#1#3{\vrule\@width\wd\uwa@body\@height\z@\@depth\z@}$}%
  \vtop{\offinterlineskip\m@th
    \hbox{\copy\uwa@body}%
    \kern-\fontdimen5#2\tw@      
    \hbox to\wd\uwa@body{\hfil\scalebox{1}[-1]{\copy\uwa@acc}\hfil}}}
\newcommand{\underwideaccent}[2]{%
  \mathchoice
    {\uwa@\displaystyle      \textfont         {#1}{#2}}%
    {\uwa@\textstyle         \textfont         {#1}{#2}}%
    {\uwa@\scriptstyle       \scriptfont       {#1}{#2}}%
    {\uwa@\scriptscriptstyle \scriptscriptfont {#1}{#2}}}
\makeatother
\newcommand{\underwidehat}[1]{\underwideaccent\widehat{#1}}

\makeatother

\makeatletter
\newsavebox\wacc@body
\newsavebox\wacc@acc
\newcommand*\wideaccentexponent{0.15}
\newcommand*\wacc@do[4]{%
  \sbox\wacc@body{$\m@th#1{#4}$}%
  \sbox\wacc@acc {$\m@th#1#3$}%
  \@tempdima=\fontdimen5#2\tw@          
  \ifdim\ht\wacc@body<\@tempdima \@tempdima=\ht\wacc@body \fi
  \edef\wacc@v{\fpeval{max(1,(\wd\wacc@body/\wd\wacc@acc)**\wideaccentexponent)}}%
  \vbox{\offinterlineskip\m@th
    \hbox to\wd\wacc@body{\hss
      \ifdim\wd\wacc@acc<\wd\wacc@body
        \resizebox{\wd\wacc@body}{\wacc@v\ht\wacc@acc}{\copy\wacc@acc}%
      \else \copy\wacc@acc \fi\hss}%
    \kern-\@tempdima
    \hbox{\copy\wacc@body}}}
\newcommand{\wideaccent}[2]{\mathchoice
  {\wacc@do\displaystyle      \textfont        {#1}{#2}}%
  {\wacc@do\textstyle         \textfont        {#1}{#2}}%
  {\wacc@do\scriptstyle       \scriptfont      {#1}{#2}}%
  {\wacc@do\scriptscriptstyle \scriptscriptfont{#1}{#2}}}
\makeatother
\newcommand{\reallywidehat}[1]{\wideaccent{\mathchar"0362}{#1}}

\newcommand{\dist}{\operatorname{dist}}
\newcommand{\diam}{\operatorname{diam}}

\newcommand{\tikzmark}[1]{\tikz[overlay,remember picture] \node (#1) {};}
\newlength{\mypadding}
\newlength{\mypaddingleft}
\newlength{\mypaddingright}
\newlength{\mycellwidth}
\newlength{\myApadding}
\newcommand{\DrawBox}[1][]{%
    \tikz[overlay,remember picture,fill opacity=0.1,draw opacity=0.4]{
    \draw[blue,fill=blue]
      ($(left#1)+(-\mypaddingleft,2ex)$) rectangle
      ($(right#1)+(\mypaddingright,-.3ex)$);}
}
  
\makeatletter
\renewcommand*\env@matrix[1][*\c@MaxMatrixCols c]{%
  \hskip -\arraycolsep
  \let\@ifnextchar\new@ifnextchar
  \array{#1}} 
\makeatother

\def\XXint#1#2#3{{\setbox0=\hbox{$#1{#2#3}{\int}$}
\vcenter{\hbox{$#2#3$}}\kern-.5\wd0}}

\mathchardef\ordinarycolon\mathcode`\:
\mathcode`\:=\string"8000
\begingroup \catcode`\:=\active
  \gdef:{\mathrel{\mathop\ordinarycolon}}
\endgroup

\makeatletter
\def\@captionfont{\footnotesize} 
\makeatother

\title[Limits of the least discrete-valued supersolutions]{On the
  limits\\ of the least discrete-valued supersolutions\\ in the discrete
  Dirichlet problem\\ for the discrete Laplacian}
\author{Arshak Petrosyan}
\thanks{Part of this work was completed in the period when the author was
  supported by NSF Grant DMS-1800527}
\address{Department of Mathematics, Purdue University, West Lafayette,
  IN 47907, USA}
\email{arshak@purdue.edu}

\begin{document}

\begin{abstract} We consider the least $h\Z$-valued
  supersolutions of the
  discrete Dirichlet problem for the discrete Laplacian in $\Omega\cap h\Z^2$
  with continuous boundary values $g$ in a neighborhood of
  $\partial\Omega$ (upper Perron solutions), where $h>0$ and $\Omega$ is a
  bounded open convex set in $\R^2$. We show that the discreteness in values
  forces the upper $h\Z$-valued Perron solutions to converge to the
  integer-sloped 
  concave envelope $\widehat g$ of the boundary data $g$ as $h\to 0+$,
  locally uniformly in $\Omega$, 
  instead of the solution of the Dirichlet problem in $\Omega$ for the
  boundary values $g$, as in the case or $\R$-valued Perron solutions. 
\end{abstract}

\maketitle
\setcounter{footnote}{1}

\section{Introduction} The purpose of this paper is to explain the
stable polygonal structures appearing in the least $\Z$-valued discrete
superharmonic functions on subsets of $\Z^2$ subject to Dirichlet-type
boundary conditions (upper Perron solutions).

The author's original motivation was an attempt to get insights into
intricate patterns appearing in the Abelian sandpile model \cite{LP10}. There is an
important object in that model, called \emph{odometer function}, which is the least $\Z$-valued supersolution of an obstacle problem on
$\Z^2$, see \cite{FLP10}. The idea was to understand the effect of restricting the
values to $\Z$ in a simpler ``toy'' discrete variational problem:
the discrete Dirichlet problem for the discrete Laplacain. Ultimately, it
turned out to be quite different from the obstacle problem
(\cites{PS13,LPS16}) and required different scaling to preserve the observed (concave integer-slopped
polygonal) structure. Nevertheless, the author believes that the
results are sufficiently intriguing and interesting by themselves to warrant this paper.

\begin{figure}[t]
  \centering
  \begin{picture}(200,150)
    \put(0,0){\includegraphics[width=200pt]{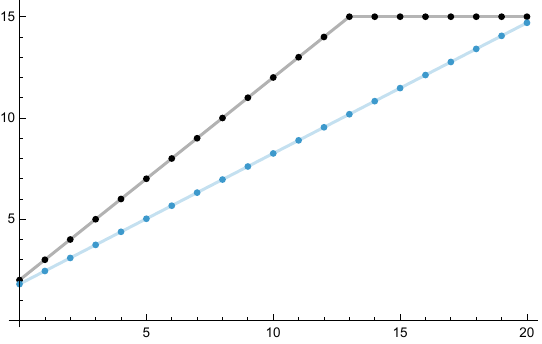}}
  \end{picture}
\caption{The graphs of $\Z$-valued (black dots) and $\R$-valued (blue
  dots) least 
  supersolutions on $E\cup\partial^1 E=\{0,1,\dots, 20\}$ with
  $g(0)=1.8$, $g(20)=14.7$.}
\label{fig:uZuR}
\end{figure}

More specifically, we look at the following problem. For a bounded
set $E\subset\Z^d$ (typically $E=\Omega\cap\Z^d$ for a bounded domain
$\Omega\subset\R^d$) let $\partial^1 E$ denote the boundary of $E$
with respect to $\Z^d$, namely, set of points $y\in \Z^d\setminus E$
such that $|y-x|=1$ for some $x\in E$. Then, given boundary values $g:\partial^1 E\to
\R$ we want to find the least $\Z$-valued supersolution (upper Perron
solution) of the discrete Dirichlet problem, i.e., minimal $u:E\cup \partial^1 E\to \Z$
that satisfies 
$$
\Delta^1u(x)\leq 0\quad\text{for }x\in E,\quad u(x)\geq
g(x)\quad\text{for }x\in\partial^1E,
$$
where
$$
\Delta^1u(x)=\sum_{\substack{|y-x|=1\\y\in\Z^d}} (u(y)-u(x))
$$
is the \emph{discrete Laplacian} on $\Z^d$. It is easy to see that the least
supersolution exists\footnote{Indeed, we may considers only supersolutions not
exceeding $\max_{\partial^1E}g$ and there are only finitely many of
them; taking their minimum produces the least
supersolution.}. However, because of the discreteness of the values
taken by this function, we don't generally expect it to be discrete
harmonic (i.e., satisfy $\Delta^1 u=0$) in $E$, in contrast with the $\R$-valued minimal supersolutions.

\begin{figure}[t]
  \centering
  \begin{picture}(400,163)
    \put(0,0){\includegraphics[width=200pt]{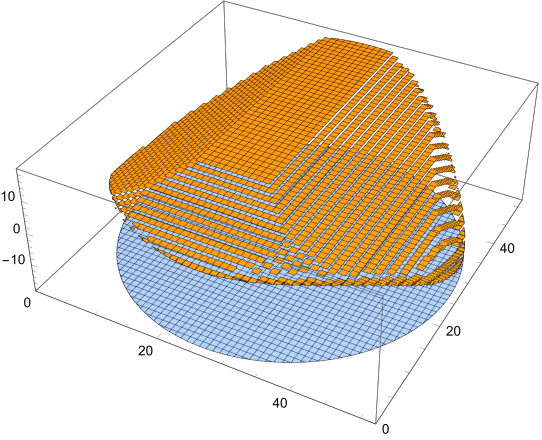}}
    \put(200,0){\includegraphics[width=200pt]{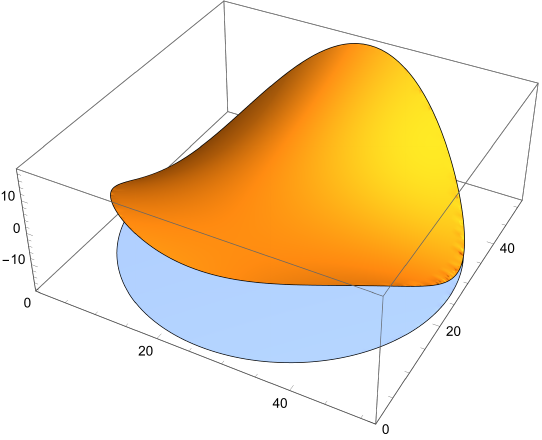}}
  \end{picture}
\caption{The graph of a least $\Z$-valued
  supersolution (on the left) on $E=\Omega\cap \Z^2$,
  $\Omega=B_{25}(26,26)$ with that of a corresponding harmonic
  function (on the right).}
\label{fig:uZuR2}
\end{figure}

It is quite straightforward to experiment with this problem in
dimension $d=1$. Let $E=\{1,\dots,
n-1\}\subset\Z$, and $g:\partial^1E=\{0,n\}\to\R$ be given by $g(0)=a$, $g(n)=b>0$. Then it
is not hard to realize that the least $\Z$-valued supersolution on
$E\cup\partial^1E$ will
be the integer-sloped piecewise-linear function 
$$
u(x)=\min\{\lceil a\rceil+(\lfloor\kappa\rfloor+1) x ,\lceil
b\rceil+\lfloor\kappa\rfloor(x-n)\},\quad\kappa=(\lceil b\rceil-\lceil
a\rceil)/n,
$$
while the minimal $\R$-valued supersolution would be the perfectly linear
$$
u(x)=a+\kappa x,\quad \kappa=(b-a)/n,
$$
see Fig.~\ref{fig:uZuR}. An immediate observation is that the
discrete-valued least supersolutions favor integer slopes. Moreover, if we
scale by a factor of $h=1/n$, both in the domain and the range,
while maintaining the limits $a/n\to A$, $b/n\to B$, then the they
will converge to an integer-sloped function
$$
\widehat\ell(x)=\min\{A+(\lfloor\kappa\rfloor+1) x ,B
+\lfloor\kappa\rfloor(x-1)\},\quad x\in[0,1],\ \kappa=B-A.
$$
It turns out that something similar continues to hold
also in dimension $d=2$. Experimenting with various sets $E=\Omega^1\subset \Z^2$,
for open $\Omega\subset\R^2$, and boundary data $g$, one can observe that the upper Perron solutions tend
to form polygonal regions with integer slopes.  What is more
interesting is that they also appear to be concave for convex
$\Omega$, see Fig~\ref{fig:uZuR2}.

In the next section we give precise definitions and state a conjecture
about this phenomenon in all dimensions $d$ (see
Conjecture~\ref{conj:main}). The main result of this paper is the
proof of that conjecture in dimension $d=2$.

\section{Background and Main Results}\label{sec:main-res}

\subsection{Perron solutions of the Dirichlet problem}\label{sec:perr-solut-dirichl}
Let $\Omega$ be a bounded open set in $\R^d$ and $g:\partial \Omega\to\R$ be a
continuous function. Recall that the \emph{Dirichlet problem} for the
Laplacian is to find a harmonic function $u$ in $\Omega$ that continuously
equals to $g$ on $\partial \Omega$:
$$
\Delta u=0\quad\text{in }\Omega,\quad \lim_{\substack{y\to
    x\\y\in \Omega}} u(y)=g(x),\quad x\in\Omega.
$$
A classical approach of Perron \cite{Per23} to solve
this problem is to consider the class $\widebar{\mathcal{S}}_g$ of
supersolutions of the problem, i.e., functions satisfying
$$
\Delta v\leq 0\quad\text{in }\Omega,\quad  \liminf_{\substack{y\to
    x\\y\in \Omega}} v(y)\geq g(x),\quad x\in\partial\Omega
$$
and then take the pointwise infimum
$$
\widebar{u}_g(x)=\inf_{v\in\widebar{\mathcal{S}}_g} v(x),\quad x\in\Omega,
$$
which can be shown to be harmonic in $\Omega$. Similarly, one can
consider the class  $\wideunderbar{\mathcal{S}}_g$ of subsolutions of the
Dirichlet problem, i.e., functions satisfying
$$
\Delta v\geq 0\quad\text{in }\Omega,\quad  \limsup_{\substack{y\to
    x\\y\in \Omega}} v(y)\leq g(x),\quad x\in\partial\Omega
$$
and then take the pointwise supremum
$$
\wideunderbar{u}_g(x)=\inf_{v\in\wideunderbar{\mathcal{S}}_g} v(x),\quad x\in\Omega,
$$
which would be another contender for the solution of the Dirichlet
problem. Then Wiener \cite{Wie25} noticed that 
these two harmonic functions
actually coincide
$$
\widebar{u}_g=\wideunderbar{u}_g\quad\text{in }\Omega
$$
for any continuous $g$ on $\partial\Omega$, without any regularity
assumptions on $\partial\Omega$. Their common value $u_g$ is known as
the \emph{Perron}, or more completely \emph{Perron-Wiener-Brelot solution} of the
Dirichlet problem. Wiener's celebrated criterion \cite{Wie24} then establishes
whether $x\in\partial \Omega$ is regular, i.e., whether
$$
\lim_{\substack{y\to x\\y\in \Omega}} u_g(y)=g(x)
$$
for any continuous $g$; see also \cite{GT01}*{Chap.~2}.

\subsection{Discrete Dirichlet problem}\label{sec:discr-dirichl-probl}
A discrete version of the Dirichlet problem is as follows. For $h>0$
(\emph{step size}) consider the grid
$$
h\Z^d=\{x=h(n_1,\ldots,n_d): n_1,\ldots,n_d\in\Z\}
$$
and let
$$
\Omega^h=\Omega\cap h\Z^d.
$$
We then define its grid boundary $\partial^h\Omega^h$ as the set of
points, that are not in $\Omega^h$ but one step away:
$$
\partial^h\Omega^h=\{x\in
h\Z^d\setminus\Omega^h: |x-y|=h\text{ for some }y\in\Omega^h\}.
$$
Assuming that the function $g$ is extended continuously to a
neighborhood of $\partial\Omega$ (or even uniformly continuously to
all of $\R^d$), we would like to find a function
$u:\Omega^h\cup\partial^h\Omega^h\to \R$ that satisfies
$$
\Delta^h u=0\quad\text{in }\Omega^h,\quad u=g\quad\text{on
}\partial^h\Omega^h.
$$
Here $\Delta^h$ is the \emph{discrete Laplacian}, which is a difference operator
defined by
\begin{align*}
\Delta^h v(x)&=\frac{1}{h^2}\sum_{\substack{|y-x|=h\\y\in
  h\Z^d}}(v(y)-v(x))\\
             &=\sum_{i=1}^d\frac{v(x+e_ih)+v(x-e_ih)-2v(x)}{h^2}.
\end{align*}
We refer to the problem above as the \emph{discrete Dirichlet problem}
  for  the discrete Laplacian. The problem has a unique
  solution $u^h_g$. Indeed, this is essentially a finite-dimensional
  square linear system of
  equations, and the existence of a unique solution $u^h_g$ follows
  from the uniqueness (of the corresponding nonhomogeneous/Poisson
  problem), which in turn follows from a discrete version of the
  maximum principle; see e.g.\ \citelist{\cite{Hei49}\cite{Jos13}*{Chap.~4}}. The Perron method works also in this case: the
  solution $u^h_g$ is realized as the pointwise infimum, and in fact
  the minimal element 
$\widebar{u}^h_g$ of the class 
$\widebar{\mathcal{S}}^{\,h}_g$ of supersolutions of the discrete
Dirichlet problem, i.e., functions
$v:\Omega^h\cup\partial^h\Omega^h\to\R$ such that
$$
\Delta^h v\leq 0\quad\text{in }\Omega^h,\quad v\geq g\quad\text{on
}\partial^h\Omega^h.
$$
Similarly, $u^h_g$ coincides also with the greatest subsolution
$\wideunderbar{u}^h_g$, or the maximal element of the similarly defined
class $\wideunderbar{\mathcal{S}}^h_{\,g}$.

A natural question is then what happens to the solutions $u^h_g$ as
$h\to 0+$. At least under some conditions on $\Omega$ and the
functions $g$ it is known that $u^h_g\to u_g$ locally uniformly in $\Omega$
in the sense that for any $K\Subset\Omega$
$$
\lim_{h\to 0+}\sup_{K^h} |u_g^h-u_g|=0,
$$
where $K^h=K\cap h\Z^d$, with the proofs going back to a foundational
papers by Phillips and Wiener \cite{PW23}, Courant, Friedrichs, and
Lewy \cite{CFL67} in $d=2$; see also \cite{Jos13}*{Chap.~4}.

\subsection{Discrete-valued discrete Dirichlet problem}\label{sec:discr-valu-discr}

We are now stating the core problem we are studying in this paper. Our
goal is to understand what happens in the above discrete Dirichlet
problem if we consider only $h\Z$-valued functions. More specifically,
consider the subclass 
$\myoverbracket{\mathcal{S}}^{\,h}_g\subset\widebar{\mathcal{S}}^{\,h}_g$
consisting of $h\Z$-valued
supersolutions of the discrete Dirichlet problem above and let
$\myoverbracket{u}^{\,h}_g$ be the upper Perron
solution with respect to $\myoverbracket{\mathcal{S}}^{\,h}_g$ given by
$$
\myoverbracket{u}^{\,h}_g(x)=\inf_{v\in\myoverbracket{\mathcal{S}}^{\,h}_g}v(x),\quad x\in\Omega^h\cup\partial^h\Omega^h.
$$
Note that the class $\myoverbracket{\mathcal{S}}^{\,h}_g$ is nonempty,
closed under taking the pointwise minimum, and has only finitely many elements that are bounded by a given
constant. Thus,
$\myoverbracket{u}^{\,h}_g\in\myoverbracket{\mathcal{S}}^{\,h}_g$ and
is the minimal member of that class. It is also clear that
$\myoverbracket{u}^{\,h}_g$ does not have to coincide with the ($\R$-valued)
solution $u^h_g$ of the discrete Dirichlet problem. Yet a natural
question is whether the difference disappears in the
limit as $h\to 0+$ or if $\myoverbracket{u}^{\,h}_g$ converge to an
entirely different limit. In fact, numerical experimentation suggests
that the limit is nothing other than the \emph{integer-sloped concave 
  envelope} of $g$ on $\partial\Omega$ defined by 
\addtolength{\multlinegap}{6em}%
\begin{multline*}
\widehat g(x):=\inf_{m\in\Z^d} (m\cdot x+c_m),\quad x\in\widebar{\Omega},\\
c_m=\sup_{y\in\partial\Omega} (g(y)-m\cdot y).
\end{multline*}
\addtolength{\multlinegap}{-6em}%
\begin{conjecture}\label{conj:main}
 Let $\Omega$ be a bounded open convex set in
  $\R^d$ and $g:\partial\Omega\to\R$ a continuous function, extended
  continuously to a neighborhood of $\partial\Omega$. For small $h>0$,
  let
  $\myoverbracket{u}^{\,h}_g$ be the least $h\Z$-valued supersolution for the discrete Dirichlet problem for
  the discrete Laplacian $\Delta^h$ on
  $\Omega^h$ with boundary values $g$ on $\partial^h\Omega^h$. Then
  $$
  \myoverbracket{u}^{\,h}_g\to \widehat
  g\quad\text{as $h\to 0+$ locally uniformly in }\Omega,
  $$
  in the sense that for any $K\Subset\Omega$
  $$
\lim_{h\to0+}\sup_{K^h} \left|\myoverbracket{u}^{\,h}_g-\widehat g\right|=0,
  $$
where $K^h=K\cap h\Z^d$.
\end{conjecture}

\begin{remark}Similarly, if we consider the subclass
$\myunderbracket{\mathcal{S}}^{h}_{\,g}\subset\wideunderbar{\mathcal{S}}^{\,h}_g$
of $h\Z$-valued subsolutions of the discrete Dirichlet problem and the
corresponding lower Perron solution $\myunderbracket{u}^{h}_{\,g}$,
then the converge above would also imply that
$$
  \lim_{h\to0+}\sup_{K^h} \bigl|\myunderbracket{u}^{h}_{\,g}-\underwidehat{g}\bigr|=0,
  $$
where $\underwidehat{g}$ is the integer-sloped convex envelope
of $g$. This follows immediately from the representations
$\myunderbracket{u}^{h}_{\,g}=-(\myoverbracket{
  -u}^{\,h}_{-g})$ and 
$\underwidehat{g}=-(\widehat{-g})$.
\end{remark}

As we observed in the introduction, Conjecture~\ref{conj:main} is readily
verified in dimension $d=1$. In this paper, we give a complete proof
of this conjecture in dimension $d=2$.

\begin{theorem}[Main Result]\label{thm:main} Conjecture~\ref{conj:main} holds in dimension $d=2$.
\end{theorem}

At the end of the paper, we also discuss the proof of
Conjecture~\ref{conj:main} in higher dimensions and reduce it to a
verification of a particular statement (Conjecture~\ref{conj:init-lin-high-d}).

\subsection{Structure of the paper and the outline of the proof.}\mbox{}

\begin{figure}[t]
  \centering
  \begin{picture}(250,196)
    \put(0,0){\includegraphics[width=250pt]{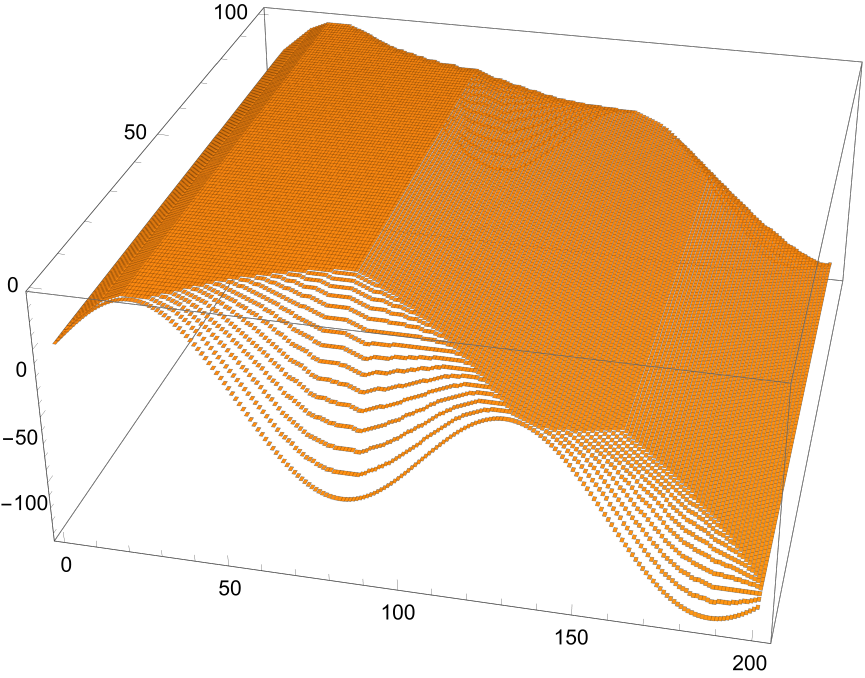}}
  \end{picture}
\caption{The graph of function $u$ is Lemma~\ref{lem:init-Lip} with
  $n=200$, $m=100$, $\phi(x)=\frac14\sin 12x-\frac12 x$.}
\label{fig:sawtooth-graphs-init-Lip}
\end{figure}

\begin{list}{$\circ$}{}
\item In Sec.~\ref{sec:integ-slop-conc-1d} we introduce and study the
class $\widehat\L_M([a,b])$ of $M$-Lipschitz concave piecewise-linear
functions with integer slopes on $[a,b]\subset\R$. We also characterize the concave integer-sloped envelopes of Lipschitz
functions on $[a,b]$.

\item In Sec.~\ref{sec:integ-slop-conc-2d} we consider the class
  $\widehat\L_M(\widebar{\Omega})$ of $M$-Lipschitz concave piecewise-linear
  functions with integer-component slopes on bounded convex open sets
  $\Omega$ in $\R^2$, as well as the class
  $\widetilde\L_M(\widebar{\Omega})$ of $M$-Lipschitz functions on
  $\Omega$ for which the restrictions to horizontal and vertical
  cross-section of $\widebar\Omega$ are in the corresponding
  one-dimensional classes $\widehat\L_M$. We establish a somewhat unexpected
  result that
  $\widetilde\L_M(\widebar{\Omega})=\widehat\L_M(\widebar{\Omega})$,
  which is completely false is we drop the requirement that the slopes
  are in $\Z$. This is the result that ultimately implies the joint
  concavity of the limits of the upper Perron solutions $\myoverbracket{u}^{\,h}_g$.

\item Sec.~\ref{sec:sawtooth-induction} is the technical core of the
  paper. Most of the section is devoted to the construction of a
  precise minorant for a nonnegative $\Z$-valued discrete superharmonic function
  $u$ on a rectangle
  $\{0,1,\ldots,n\}\times\{0,1,\ldots,m\}\subset\Z^2$ with boundary
  condition
  $$
  u(n,\cdot)\geq N,
  $$
  for some $N\in\N$.
The construction is based on a systematic application the
super-mean-value property by identifying a pattern in the
estimates. We call this construction ``sawtooth induction'' (see
Figs.~\ref{fig:sawtooth}, \ref{fig:sawtooth-graphs}). Based on
this, we then show an important result that if $u$ is a $\Z$-valued
discrete superharmonic on $\{0,1,\ldots,n\}\times\{0,1,\ldots,m\}$ with
$$
u(i,j)\geq n\,\phi(i/n)
$$
for an $M$-Lipschitz function $\phi$ on $[0,1]$, then on a slightly narrower
rectangle
$\{0,1,\ldots,n\}\times\{c_{\phi}\lfloor\sqrt{n}\rfloor,\ldots,m-c_{\phi}\lfloor\sqrt{n}\rfloor\}$
we have
$$
u(i,j)\geq n\,\widehat\phi(i/n)-2M,
$$
where $\widehat\phi$ is the concave integer-sloped envelope of $\phi$
on $[0,1]$ (see Lemma~\ref{lem:init-Lip}, Fig.~\ref{fig:sawtooth-graphs-init-Lip}).

\item In Sec.~\ref{sec:limiting-minorants} we introduce the notion of
  uniform and locally uniform limiting minorants for the upper Perron
  solution $\myoverbracket{u}^{\,h}_g$, as well as construct such
  minorants for regular boundary data $g$ with the help of quadratic
  polynomial barriers at every boundary point. 

\item In Sec.~\ref{sec:impr-limit-minor} we use the process of
  successive replacements of cross-sections of the minorants with
  their integer-sloped concave envelopes, alternating the horizontal
  and vertical directions (see Fig.~\ref{fig:concavification}) in a
  special (admissible) class of convex domains. In the limit, combined
  with the joint concavity result of
  Sec.~\ref{sec:integ-slop-conc-2d}, we deduce that the integer-sloped
  concave envelope of a Lipschitz locally uniform limiting minorant
  is a similar minorant.

\item  Finally, in Sec.~\ref{sec:proof-main-result}, we combine the preceding arguments to complete the proof of Theorem~\ref{thm:main}, restated there as Theorem~\ref{thm:main-full}.
  
\item In the concluding Sec.~\ref{sec:higher-dimensions}, we reduce the validity of Conjecture~\ref{conj:main} in higher dimensions to that of one particular statement (Conjecture~\ref{conj:init-lin-high-d}), which is a weaker version of
  Lemma~\ref{lem:init-lin} in dimension $d=2$. We show that the rest
  of the proof can be carried out similarly to the two-dimensional case. 
\end{list}

\subsection{Notation}
We use fairly standard notation throughout the paper. However, we would like to mention a few specific conventions to avoid possible confusion.

\makeatletter 
\newcommand\mynobreakpar{\par\nobreak\@afterheading\smallskip} 
\makeatother

For $x,y\in \R$ we denote:\mynobreakpar
\begin{list}{}{}
\item $\lfloor x\rfloor$ -- the integer part or floor of $x$: the largest $k\in\Z$ such
that $k\leq x$;
\item $\lceil x\rceil$ -- the ceiling of $x$: the smallest $k\in\Z$ such
that $k\geq x$; $\lceil x\rceil=-\lfloor -x\rfloor$;
\item $\langle x\rangle$ -- the fractional part of $x$: $\langle
x\rangle=x-\lfloor x\rfloor$;
\item $x\wedge y=\min\{x,y\}$;
\item $x\vee y=\max\{x,y\}$.
\end{list}

\section{Integer-sloped concave functions on $\R$}\label{sec:integ-slop-conc-1d}

\begin{definition} Let $I=[a,b]\subset \R$ be a closed interval and $M\in\N\cup\{0\}$. We say that
$u:I\to\R$ is of class $\widehat \L_{M}(I)$ if it is a concave piecewise
linear function with integer slopes not exceeding $M$ by absolute
value.	
\end{definition}
Note that functions $u\in\widehat\L_M(I)$ are automatically continuous and in fact are Lipschitz continuous on $I$ with Lipschitz constant $M$. We
can represent such functions in the following way. There are points
$$
a=x_{M}\leq x_{M-1}\leq\dots \leq x_k\leq x_{k-1}\leq\dots
\leq x_{-M-1}=b
$$
such that
\begin{equation}\label{eq:u-pwlin}
u(x)=\ell_k(x)=k x + c_k,\quad\text{for }x\in I_k:=[x_k,x_{k-1}],
\end{equation}
where $c_k$ are some constants, $k\in\Z$, $|k|\leq M$, with  endpoint compatibility conditions
$\ell_k(x_{k-1})=\ell_{k-1}(x_{k-1})=u(x_{k-1})$, $k=M,\ldots,-(M-1)$. Note that it
may happen that some intervals $I_k$ are singletons, but even in that case
we will define $\ell_k(x)=kx+c_k$ so that $\ell_k(x_k)=u(x_k)$. 

In certain cases, we will denote the points $x_k$ and intervals $I_k$
as above by $x_k(u)$ and $I_k(u)$ to indicate the dependence on $u$.

Alternatively, one can define $\widehat \L_{M}(I)$ as the class of
concave functions on $I$ for which the one-sided derivatives
$u'(x\pm)$ at any interior $x\in I^\circ$, as well as
$u'(a+)$ and $u'(b-)$, are integers not exceeding $M$ by absolute
value. For the interior of intervals $I_k$ above we will have
$$
I_k^\circ=\{x\in I: u'(x-)=u'(x+)=k\},\quad k\in\Z,\ |k|\leq M.
$$
Further, note that the graphs of the affine function $\ell_{k}$ in
\eqref{eq:u-pwlin} will be
supporting lines to the subgraphs of $u$ and that we can also write
\begin{equation}\label{eq:u-min-lk}
u(x)=\min_{\substack{k\in\Z\\|k|\leq
    M}}\ell_k(x)=\min_{\substack{k\in\Z\\|k|\leq M}}(kx+c_k),\qquad x\in I.
\end{equation}
It is also clear that any function of the form above, with arbitrary
choice of constants $c_k$ will be from $\widehat\L_M(I)$.

\begin{proposition}\label{prop:LM-closed} $\widehat\L_M(I)$ is closed
  under pointwise convergence.
\end{proposition}
\begin{proof} Let $\{u_n\}$ be a sequence in
  $\widehat\L_M(I)$ which converges pointwise to $u:I\to\R$. We need to
  show that $u\in\widehat\L_M(I)$. First represent each $u_n$ as
$$
u_n(x)=\min_{\substack{k\in\Z\\|k|\leq M}}
\left(kx+c^{(n)}_k\right),\quad x\in I.
$$
Next observe that by the pointwise convergence at one point and
the $M$-Lipschitz continuity, the functions $u_n$ will be uniformly
bounded. Thus, we may choose $c^{(n)}_k$
to be uniformly bounded and, passing to a
subsequence, we may assume that $c^{(n)}_k\to c_k$ as $n\to \infty$. But
then
$$
u_n(x)=\min_{\substack{k\in\Z\\|k|\leq M}} \left(kx+c^{(n)}_k\right)\to \min_{\substack{k\in\Z\\|k|\leq M}}
(kx+c_k)=u(x), \quad x\in I,
$$
implying that $u\in\widehat\L_M(I)$.
\end{proof}

The following observation on the stability of slopes for functions in
$\widehat\L_M(I)$ will be of fundamental importance, particularly for
the characterization the higher-dimensional versions of classes
$\widehat\L_M$ (see Theorem~\ref{thm:1d-conc-2d-conc}).

\begin{proposition}[Stability of slopes]\label{prop:Imstable} Let $u\in\widehat\L_M(I)$
  and $I_m(u)\supset (c,d)\neq\emptyset$ for
  an integer $|m|\leq M$. If $v\in\widehat\L_M(I)$ and
  $\|u-v\|_{L^\infty(I)}\leq \epsilon$ for $0<\epsilon<(d-c)/8$, then $I_m(v)\supset (c+4\epsilon,d-4\epsilon)$.
\end{proposition}
\begin{proof} Assuming the contrary, let $x\in(c+4\epsilon,d-4\epsilon)$, but $x\notin I_m(v)$. Then either $v'(x+)\leq m-1$ or $v'(x-)\geq m+1$.

\smallskip
1) If $v'(x+)\leq m-1$ consider the point $x+3\epsilon\in
(c,d)\subset I_m(u)$. Then by the concavity of $v$
$$
v(x+3\epsilon)\leq v(x)+3(m-1)\epsilon.
$$
On the other hand, 
$$
u(x+3\epsilon)=u(x)+3m\epsilon
$$
and using also that $|u(z)-v(z)|\leq \epsilon$ for all $z\in I$, we obtain
$$
u(x)+3m\epsilon=u(x+3\epsilon)\leq 2\epsilon+u(x)+3(m-1)\epsilon
$$
implying that $\epsilon<0$, a contradiction.

\smallskip
2) If $v'(x-)\geq m+1$, we can make a similar argument by considering
the point $x-3\epsilon$, arriving at a similar contradiction.
\end{proof}

Our next result gives a characterization of the class
$\widehat{\mathcal{L}}_M(I)$ in terms of a property that guarantees
the concavity and forces the slopes to be integers.

\begin{proposition} Let $u$ be an $M$-Lipschitz function on $I=[a,b]$ with
  the following property: for any $x,y\in I$, $x<y$,
  $$
  u(z)\geq \widehat\ell_{x,y}(z):=\min\{u(x)+(k+1)(z-x),u(y)+k(z-y)\}\quad
  $$
  for all $z\in [x,y]$, where $k=\lfloor (u(y)-u(x))/(y-x)\rfloor$. Then $u\in\widehat{\mathcal{L}}_M(I)$.
\end{proposition}
\begin{proof} Clearly $u$ is concave, since $\widehat{\ell}_{x,y}$ stays
  above the linear function $\ell_{x,y}$ that agrees with $u$ at $x$
  and $y$:
  $$
  \widehat{\ell}_{x,y}(z)\geq \ell_{x,y}(z)=u(x)+c(z-x),\quad c=(u(y)-u(x))/(y-x).
  $$
Then, the only thing we need to establish is that
$u'(x\pm)$ are integers. Now, suppose toward contradiction, that
$u'(x+)=\kappa\notin\Z$, $x\in[a,b)
$. Then $\langle \kappa\rangle
=\kappa-\lfloor\kappa\rfloor>0$. Then, there exists $y>x$ such that
$$
\frac{u(y)-u(x)}{y-x}>\kappa-\tfrac12\langle
\kappa\rangle=\kappa_1,\quad\text{with }\lfloor\kappa_1\rfloor=\lfloor\kappa\rfloor.
$$
By the inequality $u(z)\geq \widehat\ell_{x,y}(z)$, we will then have
$$
u'(x+)\geq \lfloor\kappa_1\rfloor+1=\lfloor\kappa\rfloor+1>\kappa,
$$
which is clearly a contradiction.

Arguing similarly, we can also prove that $u'(x-)\in\Z$, for $x\in(a,b]$. Thus,
$u\in\widehat{\mathcal{L}}_M(I)$, as claimed.
\end{proof}

We complete this section by considering the integer-sloped concave
envelopes of Lipschitz function in finite intervals. Namely, let $v$ be an $M$-Lipschitz function on $I=[a,b]$,
$M\in\N\cup\{0\}$ and consider its \emph{integer-sloped concave envelope}
$\widehat{v}$ on $I$:
$$
\widehat{v}(x)=\inf_{k\in\Z}(k x+\hat{c}_k),\quad \hat{c}_k=\sup_{y\in I}(v(y)-ky), \quad k\in\Z.
$$
In other words, $\widehat{v}$ is the infimum of integer-sloped affine functions
that stay above $v$ on $I$. Clearly, $v$ is a concave function. On the
other hand, from $M$-Lipschitz assumption on $v$, we see that the
affine function $\ell_a(x)=M(x-a)+v(a)$ and $\ell_b(x)=-M(x-b)+v(b)$
stay above $v$ on $I$ and consequently $\widehat{v}(x)\leq\ell_a(x)\wedge \ell_b(x)$
for $x\in I$. Hence, $\widehat{v}(a)=v(a)$, $\widehat{v}\mkern1mu'(a+)\leq M$ and
$\widehat{v}(b)=v(b)$, $\widehat{v}\mkern1mu'(b-)\geq -M$, implying that
$\widehat v\in \widehat{\mathcal{L}}_M(I)$ and in particular that
$$
\widehat{v}(x)=\min_{\substack{k\in\Z\\|k|\leq M}}(k x+\hat{c}_k).
$$
In what follows, we will let $\hat{x}_k=x_k(\widehat v)$ be as in
representation \eqref{eq:u-pwlin} for $\widehat{v}$ as a function in $\widehat{\mathcal{L}}_M(I)$, so that
$$
\widehat{v}(x)=k x+\hat{c}_k,\quad x\in[\hat{x}_k,\hat{x}_{k-1}],\
k\in\Z,\ |k|\leq M.
$$

\begin{lemma}\label{lem:vhat-coinc} Let $v$ be an $M$-Lipschitz function on $I=[a,b]$,
  $M\in\N\cup\{0\}$ and $\widehat v$  its integer-sloped concave envelope
  as above. Consider the \emph{coincidence set}
 $$
\Lambda(v)=\{x\in I: v(x)=\widehat{v}(x)\}.
 $$ 
Then $a,b\in \Lambda(v)$ and
  $$
[\hat{x}_k,\hat{x}_{k-1}]\cap \Lambda(v)\neq
\emptyset,\quad\text{for any }k\in\Z,\
|k|\leq M.
$$
In particular, if $\hat{x}_k=\hat{x}_{k-1}$, then $\hat{x}_k\in\Lambda(v)$.

Let $y_M=a$, $y_k\in [\hat{x}_k,\hat{x}_{k-1}]\cap \Lambda(v)$,
$M-1\geq k\geq -M$, $y_{-M-1}=b$. Then,
\begin{align*}
  \widehat{v}(x)&=\widehat{\ell}_{y_k,y_{k-1}}(x)\\
            &=\min\{u(y_k)+k(x-y_{k}),u(y_{k-1})+(k-1)(x-y_{k-1})\},
\end{align*}
for $x\in [y_k,y_{k-1}]$, $|k|\leq M$.  
\end{lemma}
\begin{proof} It would be sufficient to prove the first part of the
  lemma, as the equality $\widehat{v}=\widehat{\ell}_{y_k,y_{k-1}}$ on
  $[y_k,y_{k-1}]$ follows directly from construction.

  First, the argument just before the statement of this lemma shows
  that $a,b\in \Lambda(v)$.
  
  Next, suppose that $v(x)<k x+\hat{c}_k$ for all $x\in
  [\hat{x}_k,\hat{x}_{k-1}]$. Since also $v(x)\leq\widehat{v}(x)<k
  x+\hat{c}_k$ outside $ [\hat{x}_k,\hat{x}_{k-1}]$, we
  conclude that 
  $v(x)<k x+\hat{c}_k$ for all $x\in I$. But then we can find $c<\hat{c}_k$ such that $v(x)<k x+c$ on $I$, making
  $\min\{\widehat{v}(x),kx+c\}$ even smaller
  function in $\widehat{\mathcal{L}}_M(I)$ above $v$ on $I$, contradicting
  the definition of $\widehat{v}$.
\end{proof}

\section{Integer-sloped concave functions in $\R^2$}\label{sec:integ-slop-conc-2d}

\begin{definition}
Let now $\Omega\subset\R^2$ be a bounded open convex set and
$M\geq 1$. We say that $U:\widebar{\Omega}\to \R$ is of class
$\widetilde\L_M(\widebar\Omega)$ if it is $M$-Lipschitz on
$\widebar\Omega$ and 
\begin{itemize}
\item every horizontal restriction $U(\cdot,s)$ is of class
$\widehat\L_M(I^s)$, where $I^s=\{t\in\R:(t,s)\in\widebar\Omega\}$,
provided $I^s\neq \emptyset$;
\item every vertical restriction $U(t,\cdot)$ is of class
  $\widehat\L_M(J^t)$, where $J^t=\{s\in\R:(t,s)\in\widebar\Omega\}$,
  provided $J^t\neq\emptyset$.
\end{itemize}
Further, we say that $U$ is of class $\widehat\L_M(\widebar\Omega)$ if it can
be represented as
\begin{equation}\label{eq:polygonal}
U(x)=\min_{\substack{m\in\Z^2\\|m|\leq M}}L_m(x),\quad x\in\widebar{\Omega},\quad
\text{where }L_{m}(x)=m\cdot x+c_m,
\end{equation}
or in other words, $U$ has a concave polygonal graph with
integer-component slopes.
\end{definition}

It is immediate to see that $\widehat
\L_M(\widebar\Omega)\subset \widetilde\L_M(\widebar\Omega)$. It turns out, that these two classes are the same.

\begin{theorem}\label{thm:1d-conc-2d-conc} $\widetilde\L_M(\widebar\Omega)=\widehat\L_M(\widebar\Omega)$.
\end{theorem}

\begin{remark}
  This result is somewhat surprising, since the concavities
  in $x_1$ and $x_2$ alone don't imply joint the concavity in
  $(x_1,x_2)$\footnote{Examples: $U(x)=x_1x_2$ with linear horizontal and vertical
  restrictions, or $U(x)=x_1x_2-(x_1^2+x_2^2)/4$ for strictly concave
  restrictions.}. The fact that the slopes of the horizontal and vertical restrictions are integers plays a major
role here, particularly through the stability-type statement in Proposition~\ref{prop:Imstable}. 
\end{remark}

\begin{figure}
\begin{picture}(307,72)
  \put(0,0){\includegraphics[height=1in]{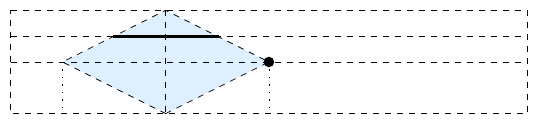}}
  \put(159,41){$x^0$}
  \put(102,24){\small $D$}
  \put(-9,55){\small $R$}
  \put(304,66){\scriptsize $x_2^0+\sigma$}
  \put(304,50){\scriptsize $x_2$}
  \put(304,35){\scriptsize $x_2^0$}
  \put(304,6){\scriptsize $x_2^0-\sigma$}
  \put(-10,-5){\scriptsize $x_1^0-\rho$}
  \put(287,-5){\scriptsize $x_1^0+\rho$}
  \put(29,-5){\scriptsize $x_1^0-2\eta$}
  \put(81,-5){\scriptsize $x_1^0-\eta$}
  \put(147,-5){\scriptsize $x_1^0$}
  \put(119,15){\scriptsize $x_1=x_1^0-4M|x_2-x_2^0|$}
\end{picture}
\caption{Proof of Theorem~\ref{thm:1d-conc-2d-conc}. Shaded region is
$D=\{-2\eta+4M|x_2-x_2^0|<x_1-x_1^0<-4M|x_2-x_2^0|,|x_2-x_2^0|<\sigma\}$}
\end{figure}
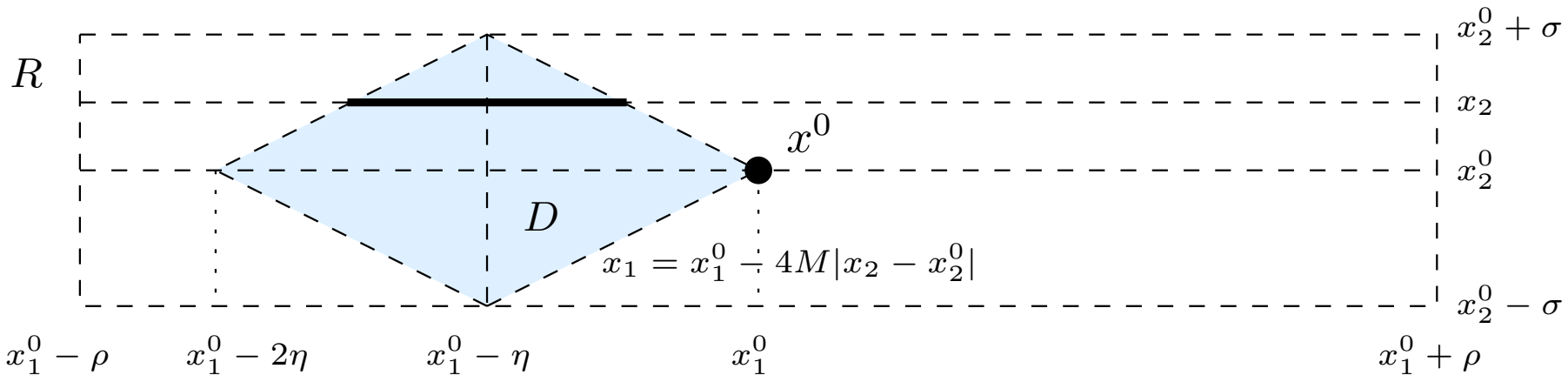

\begin{proof} The statement of the theorem will follow from the
  following claim.

\begin{claim} For any $x^0\in\Omega$, there exists
  $\delta>0$ and an integer-sloped affine function $L(x)=m\cdot x+c$
  with $m\in\Z^2$, $|m|\leq M$, such that
  $$
  U\leq L\quad\text{in }B_\delta(x^0),\quad U(x^0)=L(x^0).
  $$
\end{claim}
Indeed, the existence of the locally supporting affine function $L$ at
any $x^0\in \Omega$ first implies the concavity of $U$ in
$\Omega$\footnote{\label{fn:loc-conv-conv}%
  \emph{Proof}. For any closed line segment
  $I\Subset\Omega$ with endpoints $x^1,x^2\in\Omega$, let
  $\ell$ be an affine function such that
  $\ell(x^i)=U(x^i)$, $i=1,2$. Let $m^*=\max_{I}(\ell-U)$ and look at the set
  $E^*=\{x^*\in I:\ell(x^*)-U(x^*)=m^*$. If $m^*>0$, one can
  use the claim to show that $E^*$ is relatively open in $I$, but since it
  is also closed and nonempty, we must have $E^*=I$, implying $m^*=0$
  for all $I$, thus implying the concavity of $U$.\qed}, and then implies that the inequality
$U(x)\leq L(x)$ holds in all of $\Omega$. Further, noticing that we
can take just one (the infimum) of all supporting affine functions
with the same pair of integer slopes $m\in\Z^2$, we arrive at the representation 
\eqref{eq:polygonal}.

Now, to prove the claim, let $\rho>0$ be such that
$$
(x_1^0-\rho,x_1^0+\rho)\times(x_2^0-\rho,x_2^0+\rho)\subset \Omega.
$$
Next, let $\partial_{x_1} U(x_1^0-,x_2^0)=k\in\Z$. Then for a small $0<\eta<\frac12\rho$, we must have that
$$
k=\partial_{x_1}U(x_1,x_2^0),\quad x_1^0-2\eta<x_1<x_1^0.
$$
Since $U$ is $M$-Lipschitz, we have that
$$
\|U(\cdot,x_2)-U(\cdot,x_2^0)\|_{L^\infty((x_1^0-\rho,x_1^0+\rho))}\leq
M|x_2-x_2^0|,
$$
and thus, by Proposition~\ref{prop:Imstable}, we see that
$$
k=\partial_{x_1}U(x_1,x_2)\quad \text{in }D,
$$
where $D$ is a diamond-shaped region given by
\begin{multline*}
D:=\{(x_1,x_2):-2\eta+4M|x_2-x_2^0|<x_1-x_1^0<-4M|x_2-x_2^0|,\\*|x_2-x_2^0|<\sigma\},\quad
\sigma:=\tfrac1{4M}\eta.
\end{multline*}
Integrating along horizontal lines (in $x_1$-variable), we obtain that
$$
U(x)=U^*(x):=k(x_1-x_1^0)+u(x_2)\quad  \text{for }(x_1,x_2)\in D,
$$
where
$$
u=U(x_1^0-\eta,\cdot)+k\eta\in
\widehat{\mathcal{L}}_M([x_2^0-\sigma,x_2^0+\sigma]).
$$
We now observe that for any
$x_2\in (x_2^0-\sigma,x_2^0+\sigma)$
$$
U(\cdot,x_2)=U^*(\cdot,x_2)\quad\text{in }(x_1^0-2\eta+4M|x_2-x_2^0|,x_1^0-4M|x_2-x_2^0|)\neq\emptyset,
$$
and since $U(\cdot,x_2)$ is concave and $U(\cdot,x_2)$ is affine in $(x_1^0-\rho,x_1^0+\rho)$, we
conclude that
$$
U\leq U^*\quad\text{in } R:=(x_1^0-\rho,x_1^0+\rho)\times(x_2^0-\sigma,x_2^0+\sigma).
$$
Observe also that at the center $x^0$ of $R$ we also have
$$
U(x^0)=U^*(x^0)
$$
since $x^0\in\widebar{D}$.
Next, we use the fact that $u\in
\widehat{\mathcal{L}}_M([x_2^0-\sigma,x_2^0+\sigma])$. If
$\partial_{x_2}u(x_2^0\pm)=m_\pm\in \Z$, then $m_+\leq m_-$ and we can write
that
$$
u(x_2)\leq\min\{\ell_-(x_2),\ell_+(x_2)\},\quad \ell_{\pm}(x_2)=m_\pm(x_2-x_2^0)+u(x_2^0),
$$
while also having
$$
u(x_2^0)=\ell_-(x_2^0)=\ell_+(x_2^0).
$$
(Note that it is perfectly possible that $m_+=m_-$ and consequently $\ell_+\equiv\ell_-$.)
Thus, we have
$$
U\leq\min\{L_-,L_+\}\quad\text{in
} R,
$$
where
$$
L_\pm (x)=k(x_1-x_1^0)+m_\pm(x_2-x_2^0)+u(x_2^0),
$$
while maintaining
$$
U(x^0)=L_-(x^0)=L_+(x^0).
$$
Now, taking $L$ to be either of $L_\pm$, and noticing that $B_\sigma(x^0)\subset R$, we will have
$$
  U\leq L\quad\text{in }B_\sigma(x^0),\quad
  U(x^0)=L(x^0).
$$
Finally, noticing that $u=\ell_\pm$ on nonempty interval with
an endpoint $x_2^0$, we see that $U=L$ on a nonempty open set, implying
that we must have $|\nabla U|=|\nabla L|=|(k,m_\pm)|\leq M$ there by
$M$-Lipschitz condition.

This concludes the proof of the claim, and consequently that of the theorem.
\end{proof}

\section{The ``Sawtooth Induction''}\label{sec:sawtooth-induction}

This section is the technical core of the paper. We give an inductive
construction of explicit minorants for certain $\Z$-valued
discrete superharmonic functions on rectangles in $\Z^2$, which
plays a crucial role in establishing the convexity of the limits of
the discrete upper Peron solutions $\myoverbracket{u}^{\,h}_g$ in
horizontal and vertical directions.

Generally, if $E\subset\Z^d$, we will say $u:E\to\R$ is \emph{discrete
superharmonic} on $E$ if
$$
\Delta^1 u(x)=\sum_{|y-x|=1}(u(y)-u(x))\leq0
$$
at every $x\in E^\circ$, where $E^\circ$ is the discrete interior of $E$
which consists of all points $x\in E$ such that every $y\in\Z^d$ one
step away from $x$ is also in $E$.
This condition is equivalent to the
\emph{super-mean-value property}
$$
u(x)\ge\frac1{2d}\sum_{\substack{|y-x|=1\\y\in\Z^d}}
u(y),\quad x\in E^\circ.
$$
If additionally $u$ is $\Z$-valued, then we get an improved bound
$$
u(x)\geq\Bigl\lceil\frac1{2d}\sum_{\substack{|y-x|=1\\y\in\Z^d}}
u(y)\Bigr\rceil,\quad x\in E^\circ.
$$
Now the basic idea is that if $u:E\to \Z$ is
discrete superharmonic and $\psi$ is a given \emph{minorant} for $u$
on $E$, i.e. $u(x)\geq\psi(x)$ for
all $x\in E$, then we can replace $\psi(x)$ for $x\in
E^\circ$ with
$\Bigl\lceil\frac1{2d}\sum_{\substack{|y-x|=1\\y\in\Z^d}}
\psi(y)\Bigr\rceil$, if the latter quantity is larger, and improve on
the minorant. In fact, if we know that $u\geq g$ on $E\setminus
E^\circ\supset \partial^1 E^\circ$, a significant improvement may start near the
boundary $\partial^1E^\circ$ and propagate to
all of $E^\circ$. One can then iterate this process for a possible new
improvement of the minorant.

\begin{figure}[t]
  \centering
  \begin{picture}(420,196.2)
    \put(0,0){\includegraphics[width=180pt]{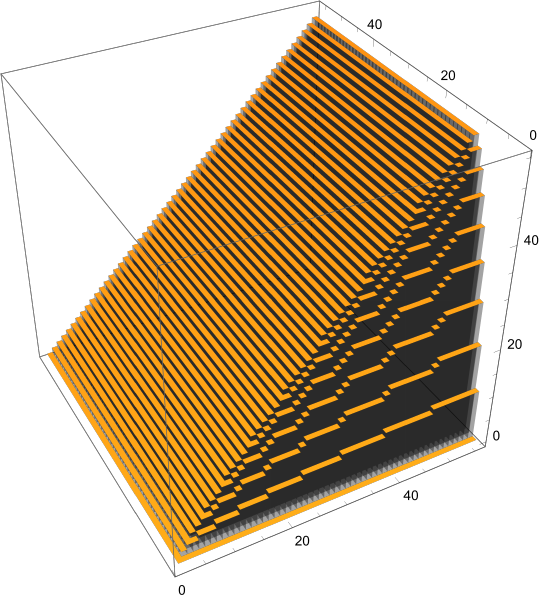}}
    \put(125,15){\footnotesize $\mathcal{B}^p$}
    \put(220,30){\includegraphics[width=132pt]{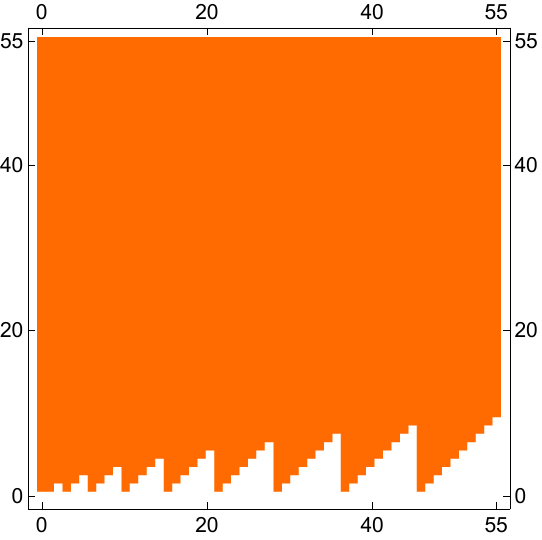}}
    \put(272,15){\footnotesize $D_1\mathcal{B}^p$}
  \end{picture}
\caption{The graphs of $\mathcal{B}^p$ and $D_1\mathcal{B}^p$ for
  $p=10$, $n=m-p=\sigma_{10}=55$. Observe the sawtooth pattern in
  $D_1\mathcal{B}^p$ and the resulting elevating staircase structure
  in the graph of $\mathcal{B}^p$. For smaller $j$, flights are
  separated by intermediate landings; however, for $j\geq p$ the
  pattern stabilizes into a continuous straight-run staircase.}
\label{fig:sawtooth-graphs}
\end{figure}

\begin{figure}[t]
  \centering
  \begin{picture}(250,193)
    \put(0,0){\includegraphics[width=250pt]{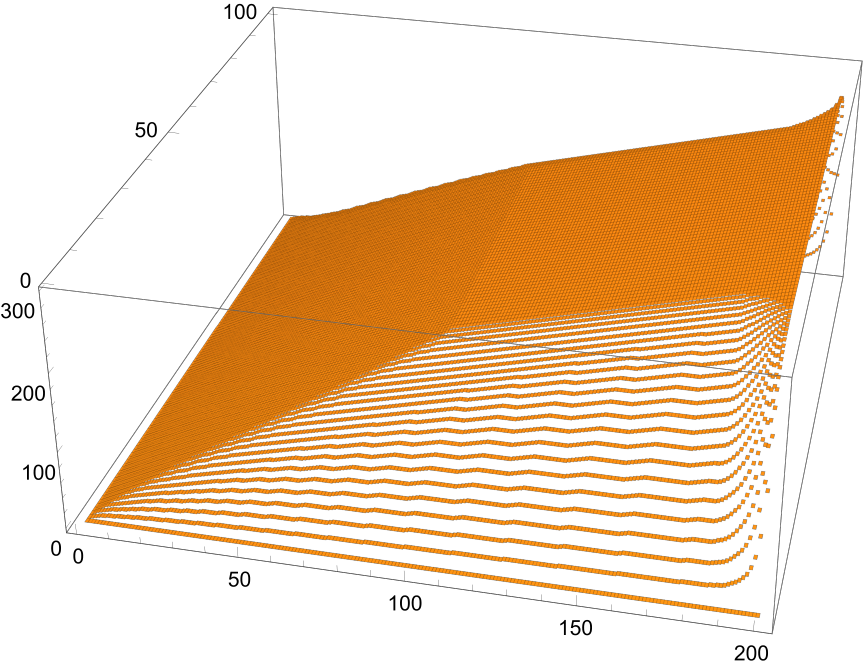}}
  \end{picture}
\caption{The graph of function $u$ is Lemma~\ref{lem:init-lin} with
  $n=200$, $m=100$, $K=1$, $A=100$.}
\label{fig:sawtooth-graphs-init-lin}
\end{figure}

Essentially, what we do in this section is the above
iterative improvement of minorants in the case of rectangles
$$
E=\{0,1,\ldots,n\}\times \{0,1,\ldots,m\},\quad n,m\in\N
$$
in $\Z^2$ and discrete superharmonic functions $u:E\to\Z$ such that
$$
u(i,j)\geq\psi(i,j)=\begin{cases} 0,& 0\leq i\leq n-1\\N, &i=n,\end{cases}
$$
with some $N\in\N$. The hope is that the iterative procedure described above can boost the minorant
from the one above to $\psi(i,j)\geq (N/n) i$ or more precisely to the
integer-sloped envelope 
$$
\psi(i,j)\geq\min\{(\lfloor N/n\rfloor+1) i,N+\lfloor N/n\rfloor(i-n)\},
$$
possibly with some small error, mimicking the one-dimensional case. We
show that this is essentially true in a slightly narrower rectangle
with $O(\sqrt{n})\leq j\leq m-O(\sqrt{n})$ in
the regime when the ratios $N/n$ and $m/n$ converge to positive
constants as $n\to\infty$ (see Figs.~\ref{fig:sawtooth-graphs},
\ref{fig:sawtooth-graphs-init-lin}). The proof of this estimate is
based on precise calculation of the values of minorants in the
transitional regions of width $O(\sqrt{n})$ near the top and the
bottom of $E$ which we accomplish by noticing the appearance of certain
specific integer-valued functions $\mathcal{A}^k$ on adjacent rectangular blocks
of size $k\times (k+1)$, $k=1,2,\ldots$, with each step of the iteration. We call the
collection of these blocks and the pieces of graphs of $\mathcal{A}^k$
over these blocks as ``sawtooth artifacts'' due to their appearance
(see Fig.~\ref{fig:sawtooth-graphs}). The fact that these artifacts
stay confined in a narrow rectangles of width $O(\sqrt{n})$ and
disappear in the scaling limit is one the fundamental reasons implying
validity of Conjecture~\ref{conj:main} in dimension $d=2$.

\subsection{\boldmath The construction blocks $\mathcal{A}^k$}

We now introduce the ``constrictions blocks'' $\mathcal{A}^k$
that play a crucial role in our iterative argument.

For $k\in\N$, let
$$
\sigma_k=\sum_{\ell=1}^k\ell=\frac{k(k+1)}2.
$$
We use the formula $\sigma_k=k(k+1)/2$ also for $k=0,-1$, which gives
$\sigma_0=\sigma_{-1}=0$.

Further, let $\mathcal{A}^k:\{1,\ldots,k\}\times\{0,\ldots,k\}\to \mathbb{Z}$ be
a mapping defined by
\begin{align*}
  \mathcal{A}^k(i,j)=a_{i,j}^k&=(k-1)+(k-2)+\cdots +(k-j)+i\wedge j \\
                              &=\sigma_{k-1}-\sigma_{k-j-1}+i\wedge j\\
                              &=\frac{j(2k-j-1)}{2}+i\wedge j,\quad i=1,\ldots, k,\ j=0,\ldots,k\\
 &=
\begin{cases}
\frac{j(2k-j-1)}{2}+j,& 1\leq i\leq k,\ 0\leq j\leq i\\
\frac{j(2k-j-1)}{2}+i, & 1\leq i\leq k,\ i\leq j\leq k.
\end{cases}
\end{align*}
We will identify $\mathcal{A}^k$ with a $k\times (k+1)$ matrix
$\left(a_{i,j}^k\right)_{\substack{i=1,\ldots,k\\j=0,\ldots,k}}$, but when
visualizing, we will use the convention that the index $i$ enumerates columns and
runs from left to right and $j$ enumerates rows and runs from bottom to top, as
on the grid $\mathbb{Z}^2$.

That is,
\begin{align*}
\mathcal{A}^k
&=\left(\begin{smallmatrix}
 \frac{k (k-1)}{2}+1 & \frac{k (k-1)}{2}+2  & \cdots  & \frac{k (k-1)}{2}+j & \cdots  & \frac{k (k+1)}{2}-1 & \frac{k (k+1)}{2} \\
 \frac{(k-1) k}{2}+1 & \frac{(k-1) k}{2}+2  & \cdots  & \frac{(k -1)k}{2}+j
                                                                      &  \cdots  & \frac{k (k+1)}{2}-1 & \frac{k (k+1)}{2}-1 \\
 \vdots  & \vdots  &   & \vdots  & \iddots  & \vdots  & \vdots  \\
 \frac{j (2k-j-1)}{2}+1 & \frac{j (2k-j-1)}{2}+2  & \cdots  & \frac{j (2k-j-1)}{2}+j & \cdots  & \frac{j (2k-j-1)}{2}+j
& \frac{j (2k-j-1)}{2}+j \\
 \vdots  & \vdots  & \iddots  &   &  & \vdots  & \vdots    \\
 3k-5 & 3k-4 & 3k-3  & 3k-3 & \cdots  & 3k-3 & 3k-3 \\
 2k-2 & 2k-1 & 2k-1  & 2k-1 & \cdots  & 2k-1 & 2k-1 \\
 k & k & k & k & \cdots  & k & k \\
 0 & 0 & 0 & 0 & \cdots  & 0 & 0 \\
\end{smallmatrix}
  \right)\\ 
 &=\left(
\begin{smallmatrix}
 \frac{k (k-1)}{2} & \cdots  & \frac{k (k-1)}{2} \\
 \frac{(k-1) k}{2} & \cdots  & \frac{(k-1) k}{2} \\
 \vdots  &   & \vdots  \\
 \frac{j (2k-j-1)}{2} & \cdots  & \frac{j (2k-j-1)}{2} \\
 \vdots  &   & \vdots  \\
 3k-6 & \cdots  & 3k-6 \\
 2k-3 & \cdots  & 2k-3 \\
 k-1 & \cdots  & k-1 \\
 0 & \cdots  & 0
\end{smallmatrix}
  \right)+
\left(
\begin{smallmatrix}
 1 & 2 & \cdots  & j & \cdots  & k-1 & k  \\
 1 & 2 & \cdots  & j & \cdots  & k-1 & k-1 \\
 \vdots  & \vdots  &   &  \vdots  & \iddots & \vdots  & \vdots  \\
 1 & 2 & \cdots  & j  & \cdots  & j & j \\
 1 & 2 & \iddots & \vdots  &   & \vdots  & \vdots  \\
 1 & 2 & 2 & 2 & \cdots  & 2 & 2 \\
 1 & 1 & 1 & 1 & \cdots  & 1 & 1 \\
 0 & 0 & 0 & 0 & \cdots  & 0 & 0
\end{smallmatrix}
\right).
\end{align*}
For illustration, these are the matrices $\mathcal{A}^k$, for
$k=1,\ldots,7$:
$$
\mathcal{A}^1=
\left(
\begin{smallmatrix}
  1 \\
  0
\end{smallmatrix}
\right),
\quad
\mathcal{A}^2=
\left(
\begin{smallmatrix}
  2 &  3\\
  2 &  2\\
  0 &  0
\end{smallmatrix}
\right)
,
\quad
\mathcal{A}^3=
\left(
\begin{smallmatrix}
  4 &  5 &  6\\
  4 &  5 &  5\\
  3 &  3 &  3\\
  0 &  0 &  0
\end{smallmatrix}
\right),
\quad
\mathcal{A}^4=
\left(
\begin{smallmatrix}
  7 &  8 &  9 & 10\\
  7 &  8 &  9 &  9\\
  6 &  7 &  7 &  7\\
  4 &  4 &  4 &  4\\
  0 &  0 &  0 &  0
\end{smallmatrix}
\right),
$$
$$
\mathcal{A}^5=
\left(
\begin{smallmatrix}
 11 & 12 & 13 & 14 & 15\\
 11 & 12 & 13 & 14 & 14\\
 10 & 11 & 12 & 12 & 12\\
  8 &  9 &  9 &  9 &  9\\
  5 &  5 &  5 &  5 &  5\\
  0 &  0 &  0 &  0 &  0
\end{smallmatrix}
 \right)
,\quad
\mathcal{A}^6=
\left(
\begin{smallmatrix}
 16 & 17 & 18 & 19 & 20 & 21\\
 16 & 17 & 18 & 19 & 20 & 20\\
 15 & 16 & 17 & 18 & 18 & 18\\
 13 & 14 & 15 & 15 & 15 & 15\\
 10 & 11 & 11 & 11 & 11 & 11\\
  6 &  6 &  6 &  6 &  6 &  6\\
  0 &  0 &  0 &  0 &  0 &  0
\end{smallmatrix}
\right)
,
\quad
\mathcal{A}^7=
\left(
\begin{smallmatrix}
22 & 23 & 24 & 25 & 26 & 27 & 28\\
22 & 23 & 24 & 25 & 26 & 27 & 27\\
21 & 22 & 23 & 24 & 25 & 25 & 25\\
19 & 20 & 21 & 22 & 22 & 22 & 22\\
16 & 17 & 18 & 18 & 18 & 18 & 18\\
12 & 13 & 13 & 13 & 13 & 13 & 13 \\
7 & 7 & 7 & 7 & 7 & 7 & 7 \\
0 & 0 & 0 & 0 & 0 & 0 & 0
\end{smallmatrix}
\right).
$$
It will also be useful to define the extension of $\widetilde{\mathcal{A}}^k$
of $\mathcal{A}^k$ both in horizontal and vertical directions by
setting $\widetilde{\mathcal{A}}^k(i,j)=\tilde{a}^k_{i,j}$ with
$$
\tilde{a}_{i,j}^k=a_{i\wedge k,j\wedge k},\quad i=1,\ldots,n,\ j=0,1,\ldots,m.
$$
Furthermore, we will set
$$
\tilde{a}_{i,j}^0=0,\quad i=1,\ldots,n,\ j=0,1,\ldots,m.
$$

\subsection{Induction Setup} We now ready to start the iterative process of
improvement of the minorants.

\begin{lemma}[Initial Step]\label{lem:AkAk1-case0}
Let $n\geq \sigma_1=1$, $m\geq 2$ and 
$$
u:\left\{0,1,\ldots,n\right\}\times \{0,1,\ldots,m\}\to
  \mathbb{Z}
$$
be discrete superharmonic. Suppose also that
\begin{itemize}
\item $u$ is nonnegative,
\item $u(n,j)\geq \sigma_{1}=1$ for $j=0,1,\ldots, m$.
\end{itemize}
Then
$$
u|_{\left\{1,\ldots,n\right\}\times\{0,\ldots,m-1\}}\geq
\widetilde{\mathcal{A}}^{1}|_{\left\{1,\ldots,n\right\}\times\{0,\ldots,m-1\}}.
$$
\end{lemma}
\begin{proof} Since $u$ is integer-valued, the inequality
  $u(n,j)\geq1$, $j=1,\ldots, m-1$ will first imply $u(i,j)\geq 1$ for
  $i=n-1$, $j=1,\ldots,m-1$ and will propagate down to $i=1$ implying
  $$
u(i,j)\geq 1,\quad\text{for }i=1,\ldots,n,\ j=1,\ldots,m-1,
$$
which is equivalent to the statement of the lemma.
\end{proof}
\begin{lemma}[Inductive Step]\label{lem:AkAk1} Let $k\in\N$, $n\geq \sigma_{k+1}$, $m\geq 2k+2$ and
  $$
  u:\left\{\sigma_{k-1}+1,\ldots,n\right\}\times \{0,1,\ldots,m\}\to
  \mathbb{Z}
  $$
  be discrete superharmonic.
Suppose also that 
\begin{itemize}
\item $u$ is nonnegative,
\item $u(n,j)\geq \sigma_{k+1}$ for $j=0,1,\ldots, m$.
\end{itemize}
Then, if
\begin{alignat*}{2}
  u\left(\sigma_{k-1}+i,j\right)&\geq  \tilde{a}_{i,j}^k,&\quad&\text{for }i=1,\ldots,n-\sigma_{k-1},\ j=0,\ldots,m-k,
\intertext{then also}
 u\left(\sigma_k+i,j\right)&\geq  \tilde{a}_{i,j}^{k+1},&\quad&\text{for }i=1,\ldots, n-\sigma_k,\ j=0,\ldots ,m-k-1.
\end{alignat*}
In other words, we have the implication
\begin{gather*}
u|_{\left\{\sigma_{k-1}+1,\ldots,n\right\}\times\{0,\ldots,m-k\}}(\sigma_{k-1}+\cdot,\cdot)\geq
\widetilde{\mathcal{A}}^k|_{\left\{1,\ldots,n-\sigma_{k-1}\right\}\times\{0,\ldots,m-k\}}
\\*[2ex]\Downarrow\\*
u|_{\left\{\sigma_k+1,\ldots,n\right\}\times\{0,\ldots,m-k-1\}}(\sigma_k+\cdot,\cdot)\geq
\widetilde{\mathcal{A}}^{k+1}|_{\left\{1,\ldots,n-\sigma_{k}\right\}\times\{0,\ldots,m-k-1\}}.
\end{gather*}
\end{lemma}
\begin{proof}
 The proof will be by induction in $k$. We will assume that either
 $k=1$, or $k\geq 2$ and the version of the lemma for $(k-1)$ holds. 
  
For $k=1$, we notice that
$$
(u(\cdot+1,\cdot+1)-1)|_{\{0,1,\ldots n-1\}\times\{0,\ldots,m-1\}}
$$
satisfies the assumptions of Lemma~\ref{lem:AkAk1-case0}, for $n$,
$m$ replaced by $n-1$ and $m-1$.

For $k\geq 2$, we start by noticing that
$$
a^k_{i+1,j+1}=k+a^{k-1}_{i,j}\quad\text{for }i=1,2,\ldots,k-1,
\ j=0,\ldots,k-1
$$
and thus also
$$
\tilde{a}^k_{i+1,j+1}=k+\tilde{a}^{k-1}_{i,j}\quad\text{for }i=1,2,\ldots,n-1,
\ j=0,\ldots,m-1.
$$
Thus, the function
$$
(u(\cdot+k,\cdot+1)-k)|_{\left\{\sigma_{k-2}+1,\ldots,n-k\right\}\times\{0,\ldots,m-1\}}
$$
satisfies the assumption of the lemma with $k$, $n$, $m$ replaced by
$k-1$, $n-k$, $m-1$.

Thus, either by Lemma~\ref{lem:AkAk1-case0} (when $k=1$) or the
inductive assumption if $k\geq 2$, we can conclude that
\begin{align*} 
u\left(\sigma_{k-1}+k+i,j+1\right)&\geq k+\tilde{a}^{k}_{i,j}\\
& =\tilde{a}^{k+1}_{i+1,j+1}-1=\frac{(j\wedge k+1)(2k-j\wedge k)}{2}+i \wedge j \wedge k
\end{align*}
for $i=1,\ldots,n-k-\sigma_{k-1}$, $j=0,\ldots,m-1-k $. Renaming $j+1$ by
$j$, we obtain
\begin{align} 
u\left(\sigma_k+i,j\right)&\geq \frac{(j\wedge (k+1))(2(k+1)-j\wedge(k+1)-1)}{2}+i\wedge(j-1)\wedge k\label{eq:ind00}\\
&= 
\begin{cases} 
  \tilde{a}^{k+1}_{i,j}   & 1\leq i\leq j\wedge(k+1)-1,\ 1\leq j\leq m-k\\
  \tilde{a}^{k+1}_{i,j}-1 & j\wedge(k+1)\leq i\leq n-\sigma_k,\ 1\leq j\leq m-k. 
\end{cases}
\label{eq:ind0}
\end{align}
Essentially, all we need is to improve the lower bound in the second row
above by $1$ for $1\leq j\leq m-k-1$.
Noticing that
$$
  \tilde{a}^{k+1}_{i,j}=\frac{(j\wedge(k+1))(2k-j\wedge(k+1)+3)}{2}=\sigma_{k+1}-\sigma_{k+1-j\wedge(k+1)}
$$
for $j\wedge(k+1)\leq i\leq n-\sigma_k$, $j=1,\ldots,m-k$, the second row in
\eqref{eq:ind0} gives
\begin{multline}\label{eq:aij-1}
u\left(\sigma_k+i,j\right)\geq \sigma_{k+1}-\sigma_{k+1-j\wedge(k+1)}-1,\\\text{for }j\wedge(k+1)\leq i\leq
  n-\sigma_k,\ j=1,\ldots,m-k.
\end{multline}
Besides, we also trivially have
\begin{equation}\label{eq:ai0}
  u\left(\sigma_k+i,0\right)\geq 0,\quad \text{for }1\leq i\leq n-\sigma_k.
\end{equation}
We now claim that actually
\begin{multline}\label{eq:ind}
  u\left(\sigma_k+i,j\right)\geq
  \sigma_{k+1}-\sigma_{k+1-j\wedge(k+1)},\\\text{for } j\wedge(k+1)\leq i\leq n-\sigma_k,\ 1\leq j\leq m-k-1.
\end{multline}
In fact, once we establish \eqref{eq:ind}, the statement of the lemma
will follow by combining it with the first row in \eqref{eq:ind0} and \eqref{eq:ai0}.

We start the proof of \eqref{eq:ind} by considering the case $j=1$. By the
discrete super-mean-value property, we have
$$
u(n-1,1)\geq \frac{u(n,1)+u(n-2,1)+u(n-1,2)+u(n-1,0)}{4}.
$$
From the assumptions on $u$, we have $u(n,1)\geq u(n,0)\geq \sigma_{k+1}\geq k+1$. By \eqref{eq:aij-1}, we have
$$
u(n-2,1)\geq \sigma_{k+1}-\sigma_{k}-1=k,\quad u(n-1,2)\geq \sigma_{k+1}-\sigma_{k-1}-1=2k.
$$
This gives
$$
u(n-1,1)\geq \frac{k+1+k+2k+0}{4}=k+\frac{1}{4}
$$
and thus
$$
u(n-1,1)\geq k+1.
$$
Arguing similarly, we can propagate this inequality all the way to
$$
u\left(\sigma_k+i,1\right)\geq k+1,\quad 1\leq i\leq n-\sigma_k
$$
provided we have
\begin{align}
  \label{eq:edge-11}
  u\left(\sigma_k+i-1,1\right)&\geq k,\\
  \label{eq:edge-12}
  u\left(\sigma_k+i,2\right)&\geq 2k.
\end{align}
For the validity of these inequalities, we note that \eqref{eq:edge-11} follows from
$$
u(\sigma_{k}+i-1,1)=u(\sigma_{k-1}+k+i-1,1)\geq \tilde{a}^{k}_{k+i-1,1}=a^k_{k,1}=k,
$$
by the assumption of the lemma, and \eqref{eq:edge-12} follows
directly from \eqref{eq:ind00}. Thus, \eqref{eq:ind} holds for
$j=1$.

We now make an inductive assumption that \eqref{eq:ind} holds
up to some $0\leq j\leq m-k-2$ and we want to bootstrap it up to
$j+1$. To this end, arguing as above, we notice that
\begin{align*}
u(n,j+1)&\geq \sigma_{k+1}\geq \sigma_{k+1}-\sigma_{k-j\wedge
          k}&&\text{(the assumption in Lemma)}\\
u(n-2,j+1) &\geq \sigma_{k+1}-\sigma_{k-j\wedge k}-1&&\text{(by
                                                       \eqref{eq:aij-1})}\\
u(n-1,j+2) & \geq \sigma_{k+1}-\sigma_{k-(j+1)\wedge k}-1&&\text{(by
                                                            \eqref{eq:aij-1})}\\
u(n-1,j) & \geq \sigma_{k+1}-\sigma_{k+1-j\wedge(k+1)}&&\text{(by
                                                            \eqref{eq:ind})}                                                            
\end{align*}
and thus by the discrete superharmonicity
\begin{multline*}
  u(n-1,j+1)\\*
\begin{aligned}
&\geq \frac{u(n,j+1)+u(n-2,j+1)+u(n-1,j+2)+u(n-1,j)}4\\
          &\geq\sigma_{k+1}-\frac{\sigma_{k-j\wedge k}+(\sigma_{k-j\wedge k}+1)+(\sigma_{k-(j+1)\wedge k}+1)+\sigma_{k+1-j\wedge(k+1)}}{4}\\
          &=\sigma_{k+1}-\sigma_{k-j\wedge k}-\frac{2+(\sigma_{k-(j+1)\wedge k}-\sigma_{k-j\wedge k})+(\sigma_{k+1-j\wedge(k+1)}-\sigma_{k-j\wedge k})}{4}.
\end{aligned}
\end{multline*}
Next, note that
\begin{multline*}
(\sigma_{k-(j+1)\wedge k}-\sigma_{k-j\wedge
  k})+(\sigma_{k+1-j\wedge(k+1)}-\sigma_{k-j\wedge k})\\*
\begin{aligned}
&=\begin{cases}(\sigma_{k-j-1}-\sigma_{k-j})+(\sigma_{k+1-j}-\sigma_{k-j})=1,& 1\leq j\leq k-1,\\
  (\sigma_0-\sigma_0)+(\sigma_1-\sigma_0)=1, & j=k,\\
  (\sigma_0-\sigma_0)+(\sigma_0-\sigma_0)=0, & k+1\leq j\leq m-k-2
\end{cases}
\end{aligned}
\end{multline*}
implying that
$$
(\sigma_{k-(j+1)\wedge k}-\sigma_{k-j\wedge k})+(\sigma_{k+1-j\wedge(k+1)}-\sigma_{k-j\wedge k})\leq 1
$$
and subsequently that
$$
u(n-1,j+1)\geq \sigma_{k+1}-\sigma_{k-j\wedge k}-\frac{3}{4}.
$$
Thus, necessarily
$$
u(n-1,j+1)\geq \sigma_{k+1}-\sigma_{k-j\wedge{k}}.
$$
Now, arguing similarly, we can propagate this inequality down to
$$
u\left(\sigma_k+i,j+1\right)\geq \sigma_{k+1}-\sigma_{k-j\wedge k},
$$
provided
\begin{align}
  \label{eq:edge-1}
  u\left(\sigma_k+i-1,j+1\right)&\geq \sigma_{k+1}-\sigma_{k-j\wedge k}-1,\\
  \label{eq:edge-2}
  u\left(\sigma_k+i,j+2\right)&\geq \sigma_{k+1}-\sigma_{k-(j+1)\wedge
                                k}-1,\\
  \label{eq:edge-3}
  u\left(\sigma_k+i,j\right)&\geq \sigma_{k+1}-\sigma_{k+1-j\wedge(k+1)}.
\end{align}
All three inequalities hold for $j\wedge k+1\leq i\leq
n-\sigma_k$. Indeed, \eqref{eq:edge-1} follows from \eqref{eq:ind00}:
\begin{align*}
u(\sigma_k+i-1,j+1)&\geq\frac{(1+j\wedge k)(2k-j\wedge
                     k)}{2}+(i-1)\wedge j\wedge k\\
  &=\frac{(1+j\wedge k)(2k-j\wedge
    k)}{2}+ j\wedge k\\
                   &=\sigma_{k+1}-\sigma_{k-j\wedge k}-1
\end{align*}
Next, \eqref{eq:edge-2} also follows from
\eqref{eq:ind00} (note that $j+2\leq m-k$):
\begin{align*}
 u\left(\sigma_k+i,j+2\right)&\geq \frac{(1+(j+1)\wedge
    k)(2k-(j+1)\wedge k)}{2}+i\wedge(j+1)\wedge k\\
  &=\frac{(1+(j+1)\wedge k)(2k-(j+1)\wedge k)}{2}+(j+1)\wedge k\\
  &=\sigma_{k+1}-\sigma_{k-(j+1)\wedge k}-1,
\end{align*}
where we have used that $i\geq j\wedge k +1\geq (j+1)\wedge
k$. 
Finally, \eqref{eq:edge-3} holds by the inductive assumption in
\eqref{eq:ind} as
$i\geq j\wedge k+1\geq j\wedge(k+1)$. Thus, we can conclude that
$$
u\left(\sigma_k+i,j+1\right)\geq \sigma_{k+1}-\sigma_{k-j\wedge
  k},\quad\text{for }i\geq j\wedge k+1.
$$
This completes the induction step and establishes \eqref{eq:ind} for
$0\leq j\leq m-k-1$,
which in turn completes the proof of the lemma.
\end{proof}

\begin{figure}[t]
\begin{tiny}
$$
\begin{matrix}[*{49}{@{\hskip\mypadding}>{\RaggedLeft\arraybackslash}p{\mycellwidth}}]
0 & 1 & 2 & 3 & 4 & 5 & 6 & 7 & 8 & 9 & 10 & 11 & 12 & 13 & 14 & 15 &
16 & 17 & 18 & 19 & 20 & 21 & 22 & 23 & 24 & 25 & 26 & 27 & 28 & 29 &
30 & 31 & 32 & 33 & 34 & 35 & 36 & 37 & 38 & 39 & 40 & 41 & 42 & 43 & 44 & 45 & 45 & 45 & 45 \\
0 & 1 & 2 & 3 & 4 & 5 & 6 & 7 & 8 & 9 & 10 & 11 & 12 & 13 & 14 & 15 &
16 & 17 & 18 & 19 & 20 & 21 & 22 & 23 & 24 & 25 & 26 & 27 & 28 & 29 &
30 & 31 & 32 & 33 & 34 & 35 & 36 & 37 & 38 & 39 & 40 & 41 & 42 & 43 & 44 & 45 & 45 & 45 & 45\\
0 & 1 & 2 & 3 & 4 & 5 & 6 & 7 & 8 & 9 & 10 & 11 & 12 & 13 & 14 & 15 &
16 & 17 & 18 & 19 & 20 & 21 & 22 & 23 & 24 & 25 & 26 & 27 & 28 & 29 &
30 & 31 & 32 & 33 & 34 & 35 & 36 & 37 & 38 & 39 & 40 & 41 & 42 & 43 & 44 & 45 & 45 & 45 & 45\\
0 & 1 & 2 & 3 & 4 & 5 & 6 & 7 & 8 & 9 & 10 & 11 & 12 & 13 & 14 & 15 &
16 & 17 & 18 & 19 & 20 & 21 & 22 & 23 & 24 & 25 & 26 & 27 & 28 & 29 &
30 & 31 & 32 & 33 & 34 & 35 & 36 & 37 & 38 & 39 & 40 & 41 & 42 & 43 & 44 & 45 & 45 & 45 & 45\\
0 & 1 & 2 & 3 & 4 & 5 & 6 & 7 & 8 & 9 & 10 & 11 & 12 & 13 & 14 & 15 &
16 & 17 & 18 & 19 & 20 & 21 & 22 & 23 & 24 & 25 & 26 & 27 & 28 & 29 &
30 & 31 & 32 & 33 & 34 & 35 & 36 & 37 & 38 & 39 & 40 & 41 & 42 & 43 & 44 & 45 & 45 & 45 & 45\\
0 & 1 & 2 & 3 & 4 & 5 & 6 & 7 & 8 & 9 & 10 & 11 & 12 & 13 & 14 & 15 &
16 & 17 & 18 & 19 & 20 & 21 & 22 & 23 & 24 & 25 & 26 & 27 & 28 & 29 &
30 & 31 & 32 & 33 & 34 & 35 & 36 & 37 & 38 & 39 & 40 & 41 & 42 & 43 & 44 & 45 & 45 & 45 & 45\\
0 & 1 & 2 & 3 & 4 & 5 & 6 & 7 & 8 & 9 & 10 & 11 & 12 & 13 & 14 & 15 &
16 & 17 & 18 & 19 & 20 & 21 & 22 & 23 & 24 & 25 & 26 & 27 & 28 & 29 &
30 & 31 & 32 & 33 & 34 & 35 & 36 & 37 & 38 & 39 & 40 & 41 & 42 & 43 & 44 & 45 & 45 & 45 & 45\\
0 & 1 & 2 & 3 & 4 & 5 & 6 & 7 & 8 & 9 & 10 & 11 & 12 & 13 & 14 & 15 &
16 & 17 & 18 & 19 & 20 & 21 & 22 & 23 & 24 & 25 & 26 & 27 & 28 & 29 &
30 & 31 & 32 & 33 & 34 & 35 & 36\tikzmark{right8} & \tikzmark{left9}37 & 38 & 39 & 40 & 41 & 42 & 43 & 44 & 45 & 45 & 45 & 45\\
 0 & 1 & 2 & 3 & 4 & 5 & 6 & 7 & 8 & 9 & 10 & 11 & 12 & 13 & 14 & 15 & 16 & 17 & 18 & 19 & 20 & 21 & 22 & 23 & 24 & 25 & 26 & 27 & 28 & \tikzmark{left8}29 & 30 & 31 & 32 & 33 & 34 & 35 & 36 & 37 & 38 & 39 & 40 & 41 & 42 & 43 & 44 & 44 & 44 & 44 & 44\\
 0 & 1 & 2 & 3 & 4 & 5 & 6 & 7 & 8 & 9 & 10 & 11 & 12 & 13 & 14 & 15 &
 16 & 17 & 18 & 19 & 20 & 21 & \tikzmark{left7}22 & 23 & 24 & 25 & 26 & 27 & 28 & 29 & 30 & 31 & 32 & 33 & 34 & 35 & 35 & 36 & 37 & 38 & 39 & 40 & 41 & 42 & 42 & 42 & 42 & 42 & 42\\
 0 & 1 & 2 & 3 & 4 & 5 & 6 & 7 & 8 & 9 & 10 & 11 & 12 & 13 & 14 & 15 &
 \tikzmark{left6}16 & 17 & 18 & 19 & 20 & 21 & 22 & 23 & 24 & 25 & 26 & 27 & 27 & 28 & 29 & 30 & 31 & 32 & 33 & 33 & 33 & 34 & 35 & 36 & 37 & 38 & 39 & 39 & 39 & 39 & 39 & 39 & 39\\
 0 & 1 & 2 & 3 & 4 & 5 & 6 & 7 & 8 & 9 & 10 & \tikzmark{left5}11 & 12 & 13 & 14 & 15 & 16 & 17 & 18 & 19 & 20 & 20 & 21 & 22 & 23 & 24 & 25 & 25 & 25 & 26 & 27 & 28 & 29 & 30 & 30 & 30 & 30 & 31 & 32 & 33 & 34 & 35 & 35 & 35 & 35 & 35 & 35 & 35 & 35\\
 0 & 1 & 2 & 3 & 4 & 5 & 6 & \tikzmark{left4}7 & 8 & 9 & 10 & 11 & 12 & 13 & 14 & 14 & 15 & 16 & 17 & 18 & 18 & 18 & 19 & 20 & 21 & 22 & 22 & 22 & 22 & 23 & 24 & 25 & 26 & 26 & 26 & 26 & 26 & 27 & 28 & 29 & 30 & 30 & 30 & 30 & 30 & 30 & 30 & 30 & 30\\
 0 & 1 & 2 & 3 & \tikzmark{left3}4 & 5 & 6 & 7 & 8 & 9 & 9 & 10 & 11 & 12 & 12 & 12 & 13 & 14 & 15 & 15 & 15 & 15 & 16 & 17 & 18 & 18 & 18 & 18 & 18 & 19 & 20 & 21 & 21 & 21 & 21 & 21 & 21 & 22 & 23 & 24 & 24 & 24 & 24 & 24 & 24 & 24 & 24 & 24 & 24\\
 0 & 1 & \tikzmark{left2}2 & 3 & 4 & 5 & 5 & 6 & 7 & 7 & 7 & 8 & 9 & 9 & 9 & 9 & 10 & 11 & 11 & 11 & 11 & 11 & 12 & 13 & 13 & 13 & 13 & 13 & 13 & 14 & 15 & 15 & 15 & 15 & 15 & 15 & 15 & 16 & 17 & 17 & 17 & 17 & 17 & 17 & 17 & 17 & 17 & 17 & 17\\
 0 & \tikzmark{left1}1 & 2 & 2 & 3 & 3 & 3 & 4 & 4 & 4 & 4 & 5 & 5 & 5 & 5 & 5 & 6 & 6 & 6 & 6 & 6 & 6 & 7 & 7 & 7 & 7 & 7 & 7 & 7 & 8 & 8 & 8 & 8 & 8 & 8 & 8 & 8 & 9 & 9 & 9 & 9 & 9 & 9 & 9 & 9 & 9 & 9 & 9 & 9\\
 0 & 0\tikzmark{right1} & 0 & 0\tikzmark{right2} & 0 & 0 &
 0\tikzmark{right3} & 0 & 0 & 0 & 0\tikzmark{right4} & 0 & 0 & 0 & 0 &
 0\tikzmark{right5} & 0 & 0 & 0 & 0 & 0 & 0\tikzmark{right6} & 0 & 0 &
 0 & 0 & 0 & 0 & 0\tikzmark{right7} & 0 & 0 & 0 & 0 & 0 & 0 & 0 &
 0\tikzmark{right8} & 0 & 0 & 0 & 0 & 0 & 0 & 0 & 0 &
 0\tikzmark{right9} & 0 & 0 & 0\\[2ex]
&
 \multicolumn{1}{@{}c@{}}{\hskip\myApadding\mathclap{\mathcal{A}^1}}&
 \multicolumn{2}{@{}c@{}}{\hskip\myApadding\mathcal{A}^2}&
 \multicolumn{3}{@{}c@{}}{\hskip\myApadding\mathcal{A}^3}&
 \multicolumn{4}{@{}c@{}}{\hskip\myApadding\mathcal{A}^4}&
 \multicolumn{5}{@{}c@{}}{\hskip\myApadding\mathcal{A}^5}&
 \multicolumn{6}{@{}c@{}}{\hskip\myApadding\mathcal{A}^6}&
 \multicolumn{7}{@{}c@{}}{\hskip\myApadding\mathcal{A}^7}&
 \multicolumn{8}{@{}c@{}}{\hskip\myApadding\mathcal{A}^8}&
 \multicolumn{9}{@{}c@{}}{\hskip\myApadding\mathcal{A}^9}
\end{matrix}
\DrawBox[1]
\DrawBox[2]
\DrawBox[3]
\DrawBox[4]
\DrawBox[5]
\DrawBox[6]
\DrawBox[7]
\DrawBox[8]
\DrawBox[9]
$$
$$
\begin{matrix}[*{48}{@{\hskip\mypadding}>{\RaggedLeft\arraybackslash}p{\mycellwidth}}]
1 & 1 & 1 & 1 & 1 & 1 & 1 & 1 & 1 & 1 & 1 & 1 & 1 & 1 & 1 &
 1 & 1 & 1 & 1 & 1 & 1 & 1 & 1 & 1 & 1 & 1 & 1 & 1 & 1 &
 1 & 1 & 1 & 1 & 1 & 1 & 1 & 1 & 1 & 1 & 1 & 1 & 1 & 1 & 1 & 1 & 0 & 0 & 0\\
 1 & 1 & 1 & 1 & 1 & 1 & 1 & 1 & 1 & 1 & 1 & 1 & 1 & 1 & 1 &
 1 & 1 & 1 & 1 & 1 & 1 & 1 & 1 & 1 & 1 & 1 & 1 & 1 & 1 &
 1 & 1 & 1 & 1 & 1 & 1 & 1 & 1 & 1 & 1 & 1 & 1 & 1 & 1 & 1 & 1 & 0 & 0 & 0\\
 1 & 1 & 1 & 1 & 1 & 1 & 1 & 1 & 1 & 1 & 1 & 1 & 1 & 1 & 1 &
 1 & 1 & 1 & 1 & 1 & 1 & 1 & 1 & 1 & 1 & 1 & 1 & 1 & 1 &
 1 & 1 & 1 & 1 & 1 & 1 & 1 & 1 & 1 & 1 & 1 & 1 & 1 & 1 & 1 & 1 & 0 & 0 & 0\\
 1 & 1 & 1 & 1 & 1 & 1 & 1 & 1 & 1 & 1 & 1 & 1 & 1 & 1 & 1 &
 1 & 1 & 1 & 1 & 1 & 1 & 1 & 1 & 1 & 1 & 1 & 1 & 1 & 1 &
 1 & 1 & 1 & 1 & 1 & 1 & 1 & 1 & 1 & 1 & 1 & 1 & 1 & 1 & 1 & 1 & 0 & 0 & 0\\
 1 & 1 & 1 & 1 & 1 & 1 & 1 & 1 & 1 & 1 & 1 & 1 & 1 & 1 & 1 &
 1 & 1 & 1 & 1 & 1 & 1 & 1 & 1 & 1 & 1 & 1 & 1 & 1 & 1 &
 1 & 1 & 1 & 1 & 1 & 1 & 1 & 1 & 1 & 1 & 1 & 1 & 1 & 1 & 1 & 1 & 0 & 0 & 0\\
  1 & 1 & 1 & 1 & 1 & 1 & 1 & 1 & 1 & 1 & 1 & 1 & 1 & 1 & 1 &
 1 & 1 & 1 & 1 & 1 & 1 & 1 & 1 & 1 & 1 & 1 & 1 & 1 & 1 &
 1 & 1 & 1 & 1 & 1 & 1 & 1 & 1 & 1 & 1 & 1 & 1 & 1 & 1 & 1 & 1 & 0 & 0 & 0\\
1 & 1 & 1 & 1 & 1 & 1 & 1 & 1 & 1 & 1 & 1 & 1 & 1 & 1 & 1 &
1 & 1 & 1 & 1 & 1 & 1 & 1 & 1 & 1 & 1 & 1 & 1 & 1 & 1 &
1 & 1 & 1 & 1 & 1 & 1 & 1 & 1 & 1 & 1 & 1 & 1 & 1 & 1 & 1 & 1 & 0 & 0 & 0\\
1 & 1 & 1 & 1 & 1 & 1 & 1 & 1 & 1 & 1 & 1 & 1 & 1 & 1 & 1 &
1 & 1 & 1 & 1 & 1 & 1 & 1 & 1 & 1 & 1 & 1 & 1 & 1 & 1 &
1 & 1 & 1 & 1 & 1 & 1 & 1\tikzmark{right8} & \tikzmark{left9}1 & 1 & 1 & 1 & 1 & 1 & 1 & 1 & 1 & 0 & 0 & 0\\
 1 & 1 & 1 & 1 & 1 & 1 & 1 & 1 & 1 & 1 & 1 & 1 & 1 & 1 & 1 & 1 & 1 & 1 & 1 & 1 & 1 & 1 & 1 & 1 & 1 & 1 & 1 & 1 & \tikzmark{left8}1 & 1 & 1 & 1 & 1 & 1 & 1 & 1 & 1 & 1 & 1 & 1 & 1 & 1 & 1 & 1 & 0 & 0 & 0 & 0\\
 1 & 1 & 1 & 1 & 1 & 1 & 1 & 1 & 1 & 1 & 1 & 1 & 1 & 1 & 1 &
 1 & 1 & 1 & 1 & 1 & 1 & \tikzmark{left7}1 & 1 & 1 & 1 & 1 & 1 & 1 & 1 & 1 & 1 & 1 & 1 & 1 & 1 & 0 & 1 & 1 & 1 & 1 & 1 & 1 & 1 & 0 & 0 & 0 & 0 & 0\\
 1 & 1 & 1 & 1 & 1 & 1 & 1 & 1 & 1 & 1 & 1 & 1 & 1 & 1 & 1 &
 \tikzmark{left6}1 & 1 & 1 & 1 & 1 & 1 & 1 & 1 & 1 & 1 & 1 & 1 & 0 & 1 & 1 & 1 & 1 & 1 & 1 & 0 & 0 & 1 & 1 & 1 & 1 & 1 & 1 & 0 & 0 & 0 & 0 & 0 & 0\\
 1 & 1 & 1 & 1 & 1 & 1 & 1 & 1 & 1 & 1 & \tikzmark{left5}1 & 1 & 1 & 1 & 1 & 1 & 1 & 1 & 1 & 1 & 0 & 1 & 1 & 1 & 1 & 1 & 0 & 0 & 1 & 1 & 1 & 1 & 1 & 0 & 0 & 0 & 1 & 1 & 1 & 1 & 1 & 0 & 0 & 0 & 0 & 0 & 0 & 0\\
 1 & 1 & 1 & 1 & 1 & 1 & \tikzmark{left4}1 & 1 & 1 & 1 & 1 & 1 & 1 & 1 & 0 & 1 & 1 & 1 & 1 & 0 & 0 & 1 & 1 & 1 & 1 & 0 & 0 & 0 & 1 & 1 & 1 & 1 & 0 & 0 & 0 & 0 & 1 & 1 & 1 & 1 & 0 & 0 & 0 & 0 & 0 & 0 & 0 & 0\\
 1 & 1 & 1 & \tikzmark{left3}1 & 1 & 1 & 1 & 1 & 1 & 0 & 1 & 1 & 1 & 0 & 0 & 1 & 1 & 1 & 0 & 0 & 0 & 1 & 1 & 1 & 0 & 0 & 0 & 0 & 1 & 1 & 1 & 0 & 0 & 0 & 0 & 0 & 1 & 1 & 1 & 0 & 0 & 0 & 0 & 0 & 0 & 0 & 0 & 0\\
 1 & \tikzmark{left2}1 & 1 & 1 & 1 & 0 & 1 & 1 & 0 & 0 & 1 & 1 & 0 & 0 & 0 & 1 & 1 & 0 & 0 & 0 & 0 & 1 & 1 & 0 & 0 & 0 & 0 & 0 & 1 & 1 & 0 & 0 & 0 & 0 & 0 & 0 & 1 & 1 & 0 & 0 & 0 & 0 & 0 & 0 & 0 & 0 & 0 & 0\\
 \tikzmark{left1}1 & 1 & 0 & 1 & 0 & 0 & 1 & 0 & 0 & 0 & 1 & 0 & 0 & 0 & 0 & 1 & 0 & 0 & 0 & 0 & 0 & 1 & 0 & 0 & 0 & 0 & 0 & 0 & 1 & 0 & 0 & 0 & 0 & 0 & 0 & 0 & 1 & 0 & 0 & 0 & 0 & 0 & 0 & 0 & 0 & 0 & 0 & 0\\
 0\tikzmark{right1} & 0 & 0\tikzmark{right2} & 0 & 0 &
 0\tikzmark{right3} & 0 & 0 & 0 & 0\tikzmark{right4} & 0 & 0 & 0 & 0 &
 0\tikzmark{right5} & 0 & 0 & 0 & 0 & 0 & 0\tikzmark{right6} & 0 & 0 &
 0 & 0 & 0 & 0 & 0\tikzmark{right7} & 0 & 0 & 0 & 0 & 0 & 0 & 0 &
 0\tikzmark{right8} & 0 & 0 & 0 & 0 & 0 & 0 & 0 & 0 &
 0\tikzmark{right9} & 0 & 0 & 0
\end{matrix}
\DrawBox[1]
\DrawBox[2]
\DrawBox[3]
\DrawBox[4]
\DrawBox[5]
\DrawBox[6]
\DrawBox[7]
\DrawBox[8]
\DrawBox[9]
$$
\end{tiny}
\caption{$\mathcal{B}^p$ and $D_1\mathcal{B}^p$ for $p=9$, $n=48$,
  $m-p=16$.  Observe the sawtooth pattern in the values of
  $D_1\mathcal{B}^p$.}\label{fig:sawtooth}
\end{figure}

\subsection{\boldmath Minorants $\mathcal{B}^p$}

We now use collect the estimates above to form minorants that we
denote $\mathcal{B}^p$.

\begin{lemma}\label{lem:ind}
Let $u:\{0,1,\ldots,n\}\times \{0,1,\ldots,m\}\to \mathbb{Z}$ be
discrete superharmonic.
Suppose also that 
\begin{itemize}
\item $u$ is nonnegative,
\item $u(n,j)\geq N$ for $j=0,1,\ldots,m$, for some $N\in \N$.
\end{itemize}
If $p\in\N$ is such that $\sigma_p\leq N$, $\sigma_p\leq n$
and $2p\leq m$, then for $k=1,\ldots,p$
$$
u|_{\left\{\sigma_{k-1}+1,\ldots,n\right\}\times\{0,\ldots,m-k\}}\left(\sigma_{k-1}+\cdot,\cdot\right)\geq\widetilde{\mathcal{A}}^k
$$
and particularly 
$$
u|_{\left\{\sigma_{k-1}+1,\ldots,\sigma_k\right\}\times\{0,\ldots,k\}}\left(\sigma_{k-1}+\cdot,\cdot\right)\geq\mathcal{A}^k.
$$
Consequently,
$$ 
u|_{\left\{0,\ldots,n\right\}\times\{0,\ldots,m-p\}}\geq\mathcal{B}^p,
$$
where $\mathcal{B}^p:\{0,\ldots,n\}\times\{0,\ldots,m-p\}\to \Z$ is
given by $\mathcal{B}^p(i,j)=b^p_{i,j}$ with
$$
b^p_{i,j}:=
\begin{cases}
\tilde{a}^k_{i-\sigma_{k-1},j}=i\wedge(j\wedge k+\sigma_{k-1})-\sigma_{k-j\wedge k-1},
  &\begin{aligned}[t]&\sigma_{k-1}+1\leq i\leq \sigma_k,\\
    &0\leq j\leq m-p,\\
    &1\leq k\leq p,
\end{aligned}\\
\tilde{a}^p_{i-\sigma_{p-1},j}=i\wedge(j\wedge
  p+\sigma_{p-1})-\sigma_{p-j\wedge p-1},
  &\begin{aligned}[t]&\sigma_{p}\leq i\leq n,\\
  &0\leq j\leq m-p.
\end{aligned}
\end{cases}
$$
\end{lemma}

\begin{proof} This follows immediately by induction from
  Lemmas~\ref{lem:AkAk1-case0} and \ref{lem:AkAk1}.
\end{proof}
\begin{remark}
We also note that we have the following property for $\mathcal{B}^p$:
$$
D_1 \mathcal{B}^p(i,j)=\mathcal{B}^p(i+1,j)-\mathcal{B}^p(i,j)=
\begin{cases}
  0, &
       \begin{aligned}[t]&\sigma_{k-1}+j\leq i\leq \sigma_k-1,\\
                         & 0\leq j\leq k-1,\\
                         & 1\leq k\leq p;
       \end{aligned}\\
  0, & \begin{aligned}[t]&\sigma_p\leq i\leq n-1,\\
                         & 0\leq j\leq m-p;
  \end{aligned}\\
       1, & \text{otherwise},
\end{cases}
$$
in $\{0,\ldots,{n-1}\}\times\{0,\ldots,m-p\}$.
\end{remark}
\begin{remark} We want to explicitly note here that as $p$ increases,
  the top bound for the index $j$, $m-p$, in the conclusion of this
  lemma decreases. This is because we ``sacrifice'' one top line to
  make the inductive step in Lemma~\ref{lem:AkAk1}. However, it is
  possible also to write the exact bound from below for $m-p<j\leq m$,
  by using the symmetry with respect to the change of variables
  $j\leadsto m-j$. Indeed, this symmetry argument yields
  $$
u(i,j)\geq\mathcal{B}^p_{i,j\wedge (m-j)}\quad 0\leq i\leq n,\ 0\leq
j\leq m.
  $$
(Recall that we assume $m\geq 2p$ in Lemma~\ref{lem:ind}.)
\end{remark}

\begin{corollary}\label{cor:lin}\pushQED{\qed} Let $u$ be as in
  Lemma~\ref{lem:ind}. Then
\[
u(i,j)\geq i\wedge \sigma_p,\quad 0\leq i\leq n,\
p\leq j\leq m-p.\qedhere
\]
\end{corollary}

We will also need the following slight extension of Lemma~\ref{lem:ind} (and
Corollary~\ref{cor:lin}) to handle the values of $N$ between $\sigma_p$ and $\sigma_{p+1}$.

\begin{lemma}\label{lem:ind-rem} Let $u$ be as in Lemma~\ref{lem:ind} and assume additionally that
  $n\geq \sigma_p+r$, $N\geq \sigma_p+r$ for some $1\leq r\leq p$, and $m\geq 2p+2$. Then
  $$
  u(\sigma_p+i,j)\geq \sigma_p+i\wedge r,\quad\text{for }1\leq i\leq
  n-\sigma_p,\ p+1\leq j\leq m-(p+1)
  $$
\end{lemma}
\begin{proof}
1) For $r=1$ consider the translates
$$
\tilde{u}(i,j)=u(i+\sigma_p,j+p)-\sigma_p
$$
defined on $\{0,1,\ldots, \tilde{n}\}\times\{0,\ldots,\tilde{m}\}$
with $\tilde{n}=n-\sigma_p$ and $\tilde{m}=m-p\geq p+1$. By
Lemma~\ref{lem:ind}, we know that
\begin{multline}\label{eq:uAp}
u(\sigma_{p-1}+i,j)\geq
\tilde{a}^p_{i,j}=\sigma_{p-1}-\sigma_{p-1-j\wedge p}+i\wedge j\wedge
p,\\1\leq i\leq n-\sigma_{p-1},\ 0\leq j\leq m-p.
\end{multline}
This implies
$$
\tilde{u}(i,j)=u(i+\sigma_p,j+p)-\sigma_p\geq \tilde{a}^p_{p,p}-\sigma_p=0,
$$
for $0\leq i\leq \tilde{n}$, $0\leq j\leq m-2p=:\tilde{\tilde{m}}\geq 2$. Besides, we also have $\tilde{u}(\tilde{n},j)=u(n,j+p)-\sigma_p\geq
r=1$ and hence, the conditions in Lemma~\ref{lem:AkAk1-case0} are met
with for $\tilde{u}$ with $n$, $m$ replaced by $\tilde{n}=n-\sigma_p$ and
$\tilde{\tilde{m}}=m-2p$, respectively.

2) Similarly, for $2\leq r\leq p$ consider the translates
$$
\tilde{u}(i,j)=u(i-\sigma_{r-1}+\sigma_p,j-(r-1)+p)-\sigma_{p}+\sigma_{r-1}
$$
defined on $\{\sigma_{r-2}+1,\ldots,\tilde n\}\times\{0,\ldots,\tilde
m\}$, with $\tilde n=n-\sigma_{p}+\sigma_{r-1}\geq \sigma_r$, and
$\tilde m=m-p+(r-1)\geq 2r$. Then, by \eqref{eq:uAp}, we have that
\begin{align*}
\tilde{u}(\sigma_{r-2}+i,j)
&=u(i+\sigma_{r-2}-\sigma_{r-1}+\sigma_p,j-(r-1)+p)-\sigma_p+\sigma_{r-1}\\
&=u(\sigma_{p-1}+i-(r-1)+p,j-(r-1)+p)-\sigma_p+\sigma_{r-1}\\
&\geq \tilde{a}^p_{i-(r-1)+p,j-(r-1)+p}-\sigma_p+\sigma_{r-1}\\
&=\sigma_{p-1}-\sigma_{r-2-j\wedge(r-1)}-(r-1)+p+i\wedge j\wedge
  (r-1)-\sigma_p+\sigma_{r-1}\\
&=\sigma_{r-2}-\sigma_{r-2-j\wedge{(r-1)}}+i\wedge j\wedge (r-1)\\*
&=\tilde{a}^{r-1}_{i,j}
\end{align*}
for $1\leq i\leq \tilde{n}$, $0\leq j\leq
m-2p+(r-1)=\tilde{\tilde{m}}-(r-1)$, with
$\tilde{\tilde{m}}=m-2p+2(r-1)\geq 2r$. Besides, we also have
\begin{multline*}
\tilde{u}(\tilde{n},j)=u(n,j-(r-1)+p)-\sigma_p+\sigma_{r-1}\geq
r+\sigma_{r-1}=\sigma_r,\\0\leq j\leq \tilde{\tilde{m}}\leq m+(r-1)-p.
\end{multline*}
and hence all conditions of Lemma~\ref{lem:AkAk1} are satisfied for
$\tilde{u}$ with $k=r-1$ and $\tilde{n}$,
$\tilde{\tilde{m}}=m-2p+2(r-1)$ is place of $n$, $m$.

Thus, for all $1\leq r\leq p$, we may conclude that
\begin{multline*}
  \tilde{u}(\sigma_{r-1}+i,j)\geq \tilde{a}^r_{i,j},\\*
  1\leq i\leq \tilde{n}-\sigma_{r-1}=n-\sigma_p,\ 0\leq j\leq \tilde{\tilde{m}}-r=m-2p-2+r.
\end{multline*}
In particular,
\addtolength{\multlinegap}{4em}%
\begin{multline*}
  \tilde{u}(\sigma_{r-1}+i,j)\geq \sigma_{r-1}+i\wedge r,\\
1\leq i\leq n-\sigma_p,\ r\leq j\leq m-2p-2+r.
\end{multline*}
\addtolength{\multlinegap}{-4em}%
Hence,
\begin{multline*}
u(\sigma_{p}+i,j)=\tilde{u}(\sigma_{r-1}+i,j+(r-1)-p)+\sigma_p-\sigma_{r-1}\geq
\sigma_p+i\wedge r,\\*
1\leq i\leq n-\sigma_p,\ p+1\leq j\leq m-p-1,
\end{multline*}
as required.
\end{proof}

\begin{corollary}\label{cor:lin-rem}\pushQED{\qed}
Let $u$ be as in Lemma~\ref{lem:ind-rem}, then 
\[
u(i,j)\geq i\wedge(\sigma_p+r),\quad 0\leq i\leq n,\ p+1\leq j\leq m-p-1.\qedhere
\]
\end{corollary}

\subsection{Further corollaries}\label{sec:further-corollaries}

We now iterate the lower bounds in Corollaries~\ref{cor:lin} and
\ref{cor:lin-rem} to obtain lower bounds in more general situations.

\begin{lemma}\label{lem:init-lin} Let $u:\{0,1,\ldots,n\}\times \{0,1,\ldots,m\}\to \mathbb{Z}$ be
discrete superharmonic. Suppose also that 
\begin{itemize}
\item $u$ is nonnegative,
\item $u(n,j)\geq N$ for all $j=0,1,\ldots,m$, for some $N\in \N$.
\end{itemize}
If $N\geq Kn+A$ with $K\in\N\cup\{0\}$ and $0\leq A\leq n$,
and $m\geq 2m_{K,n}$, with $m_{K,n}:=(K+1)(\lfloor\sqrt{2n}\rfloor+1)$ then
\begin{equation}\label{eq:K-lin-rem}
u(i,j)\geq K i+i\wedge A\quad\text{for }0\leq i\leq n,\ m_{K,n}\leq j\leq m-m_{K,n}.
\end{equation}
\end{lemma}
\begin{proof} We will prove this statement by induction in $K$.

  1) For $K=0$, we can represent $A=\sigma_p+r$, with some
  $p\in\N\cup\{0\}$ and $0\leq r\leq p$. Then using
  Corollaries~\ref{cor:lin} (when $r=0$) and \ref{cor:lin-rem} (when $1\leq r\leq p$), we deduce that
$$
u(i,j)\geq i\wedge A\quad\text{for }0\leq i\leq n,\ p+1\leq j\leq m -p-1.
$$
Since $n\geq \sigma_p$, we have $p\leq\lfloor \sqrt{2n}\rfloor$ and consequently $m_{0,n}\geq p+1$, implying \eqref{eq:K-lin-rem} for $K=0$.

2) Assume now that the statement holds for some integer $K\geq0$ and
prove it for $K+1$. Suppose now that
$$
N\geq (K+1)n+A,\ 0\leq A\leq n.
$$
Since $N\geq (K+1)n=Kn+n$, by the inductive assumption to obtain that
$$
u(i,j)\geq Ki+i\wedge n=(K+1)i\quad\text{for }0\leq i\leq n,\ m_{K,n}\leq j\leq m-m_{K,n}.
$$
Consider now the following modified function
$$
\tilde u(i,j)=u(i,m_{K,n}+j)-(K+1)i\quad 0\leq i\leq n,\ 0\leq j\leq \tilde m=m-2m_{K,n}.
$$
Then, $\tilde{u}\geq 0$ and moreover, it satisfies all assumptions of this proposition for $K=0$. Thus, we can conclude that
$$
\tilde u(i,j)\geq i\wedge A\quad 0\leq i\leq n,\ m_{0,n}\leq j\leq \tilde m-m_{0,n}
$$
and translating back, we obtain
$$
\tilde u(i,j)\geq (K+1)i+i\wedge A\quad 0\leq i\leq n,\ m_{K+1,n}\leq j\leq m-m_{K+1,n},
$$
where we have used that $m_{K+1,n}=m_{K,n}+m_{0,n}$.
\end{proof}

\begin{figure}[t]
  \centering
  \begin{picture}(250,193)
    \put(0,0){\includegraphics[width=250pt]{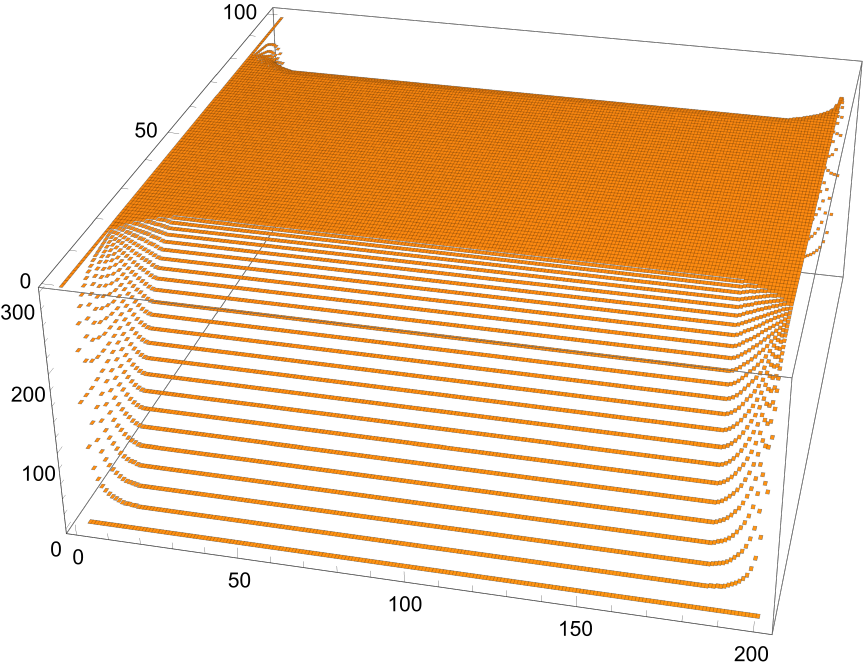}}
  \end{picture}
\caption{The graph of function $u$ is Lemma~\ref{lem:init-const} with
  $n=200$, $m=100$, $N=300$.}
\label{fig:sawtooth-graphs-init-const}
\end{figure}

\begin{lemma}\label{lem:init-const} Let $u:\{0,1,\ldots,n\}\times \{0,1,\ldots,m\}\to \mathbb{Z}$ be
discrete superharmonic. Suppose also that 
\begin{itemize}
\item $u$ is nonnegative,
\item $u(0,j)\geq N$, $u(n,j)\geq N$ for some $N\in
  \N\cup\{0\}$, for all $j=0,\ldots, m$.
\end{itemize}
If $N\leq K\lceil n/2\rceil $ with $K\in\N$,
and $m\geq 2m_{K,n}$, with $m_{K,n}:=K(\lfloor\sqrt{n}\rfloor+1)$ then
\begin{equation}\label{eq:K-const}
u(i,j)\geq N\quad\text{for }0\leq i\leq n,\ m_{K,n}\leq j\leq m-m_{K,n}.
\end{equation}
\end{lemma}
\begin{proof} Assume first that $N\leq \lceil n/2\rceil$ and represented it
  as $N=\sigma_p+r$ for $0\leq r\leq p$. Then $\sigma_p\leq \lceil
  n/2\rceil\leq(n+1)/2$,
  implying that $p\leq\lfloor\sqrt{n}\rfloor$. Because of the assumptions in the
  lemma, we can apply Corollary~\ref{cor:lin-rem} both to $u$ and its
  horizontally flipped counterpart $u(n-\cdot,\cdot)$, to obtain that
  when $m\geq 2m_{1,n}$, $m_{1,n}=\lfloor \sqrt{n}\rfloor+1$, then
  $$
  u(i,j)\geq i\wedge N,\quad u(i,j)\geq (n-i)\wedge N,\quad 0\leq i\leq n,\ m_{1,n}\leq j\leq m-m_{1,n}.
$$
Then, observing that for any $i=0,\ldots, n$, $i\vee(n-i)\geq \lceil n/2\rceil\geq N$, we conclude
$$
u(i,j)\geq N,\quad 0\leq i\leq n,\ m_{1,n}\leq j\leq m-m_{1,n}.
$$
This completes the proof for $N\leq\lceil n/2\rceil $. For larger $N$, we
consider
$$
\tilde{u}(i,j)=u(i,j+m_{1,n})-\lceil n/2\rceil,
$$
which would satisfy the assumptions of the lemma with $N-\lceil
n/2\rceil $
and $K-1$ instead of $N$ and $K$, so the statement will follow by
induction in $K$.
\end{proof}

\begin{lemma}\label{lem:init-hat} Let $\widehat\ell:[0,1]\to\mathbb{R}$ be a such that
  $$
\widehat{\ell}(x)=\min\{(K+1)x+c_0, K (x-1)+c_1\},\quad x\in[0,1]
  $$
 with $K\in\Z$, and $|K|,|K+1|,\ |\widehat\ell(0)|,\ |\widehat\ell(1)| \leq M$
  for some $M\in\N$.
  
Let $u:\{0,1,\ldots,n\}\times \{0,1,\ldots,m\}\to \mathbb{Z}$ be
discrete superharmonic and suppose that
\begin{itemize}
\item $u$ is nonnegative,
\item $u(0,j)\geq n\,\widehat\ell(0)$, $u(n,j)\geq n\,\widehat\ell(1)$ for all $j=0,\ldots, m$.
\end{itemize}
Then, if $m\geq 2m_{M,n}$, with $m_{M,n}:=4M(\lfloor
\sqrt{n}\rfloor+1) $, we have
$$
u(i,j)\geq n\,\widehat \ell(i/n),\quad i=0,1,\ldots,n,\ j=m_{M,n},\ldots, m-m_{M,n}.
$$
\end{lemma}
\begin{proof} Let
  $\widetilde{\ell}(x)=\min\{(K+1)x+\tilde{c}_0,K(x-1)+\tilde{c}_1\}$,
  where $\tilde{c}_k=\lceil n c_k\rceil/n$, $k=0,1$. Then $\widetilde{\ell}(x)\geq \widehat{\ell}(x)$, $x\in[0,1]$,
  $n\,\widetilde{\ell}(i/n)\in\Z$ for $i\in\Z$, and in fact,
  $u(0,j)\geq n\,\widetilde{\ell}(0)$ and $u(n,j)\geq n\,\widetilde{\ell}(1)$, as
  $u(0,j)$ and $u(n,j)$ are also integers, $j=0,\ldots,m$.

Next we apply Lemma~\ref{lem:init-const} to conclude that $u(i,j)\geq
n(\widetilde\ell(0)\wedge\widetilde\ell(1))$ for
$j\geq j_{M,n}=2M(\lfloor\sqrt{n}\rfloor+1)$. Then we can subtract
$n(\widetilde\ell(0)\wedge\widetilde\ell(1))$ from $u$, shift $j$ by $j_{M,n}$
units down and then apply Lemma~\ref{lem:init-lin} to $u$, or the
horizontally flipped $u(n-\cdot,\cdot)$, to conclude that
$$
u(i,j)\geq n\,\widetilde{\ell}(i/n)\geq
n\,\widehat{\ell}(i/n),\quad i=0,\ldots, n,
$$
for $j\geq 2M(\lfloor\sqrt{n}\rfloor+1)+M(\lfloor\sqrt{2n}\rfloor+1)$, provided $m$ is at
least twice than this lower bound. Thus, we can
conclude that if $m\geq 2m_{M,n}$, with $m_{M,n}=4M(\lfloor\sqrt{n}\rfloor+1)$, then
$$
u(i,j)\geq n\,\widehat \ell(i/n),\quad i=0,1,\ldots,n,\ j=m_{M,n},\ldots, m-m_{M,n},
$$
as required.
\end{proof}

In the next lemma, for the given function $\phi:[0,1]\to\mathbb{R}$ we
denote by $\widehat{\phi}$ be the integer-slopped concave
envelope of $\phi$ on $[0,1]$:
$$
\widehat{\phi}(x)=\inf_{k\in\Z}(k x+\hat{c}_k)                                                                                                                                                                                                                                                                                                                                                                                                                                                                                              ,\quad\hat{c}_k=\sup_{y\in [0,1]}(\phi(y)-k y), \quad k\in\Z.
$$
By the discussion just before Lemma~\ref{lem:vhat-coinc}, we know that if $\phi$ is $M$-Lipschitz on $[0,1]$ with
$M\in\N\cup\{0\}$, then
$\widehat{\phi}\in\widehat{\L}_M([0,1])$ and in particular,
$$
\widehat{\phi}(x)=\min_{\substack{k\in\Z\\|k|\leq M}}(k x+\hat{c}_k),\quad x\in[0,1].
$$

\begin{lemma}\label{lem:init-Lip} Let $\phi:[0,1]\to\mathbb{R}$ be
  $M$-Lipschitz on $[0,1]$ for $M\in\N\cup\{0\}$ and $\widehat
  \phi\in\widehat{\L}_M([0,1])$ its
  integer-slopped concave envelope on $[0,1]$.

Let $u:\{0,1,\ldots,n\}\times \{0,1,\ldots,m\}\to \mathbb{Z}$ be
discrete superharmonic and suppose that
$$
u(i,j)\geq n\,\phi(i/n),\quad i=0,1,\ldots,n,\ j=0,1,\ldots, m.
$$
Then, there exists a constant $c_\phi\in \N$, depending on $\phi$, such that if $m\geq 2c_\phi \lfloor\sqrt{n}\rfloor$, then 
$$
u(i,j)\geq n\,\widehat \phi(i/n)-2M,\quad i=0,1,\ldots,n,\ j=c_\phi\lfloor\sqrt{n}\rfloor,\ldots, m-c_\phi\lfloor\sqrt{n}\rfloor.
$$
\end{lemma}

\begin{proof} Let $y_M=0$,
  $y_k\in [\hat{x}_k,\hat{x}_{k-1}]\cap \Lambda(\phi)$ be as in Lemma~\ref{lem:vhat-coinc} for functions $\phi$ and $\widehat{\phi}$. Then we know that
$$
\widehat{\phi}(x)=\widehat{\ell}_{y_k,y_{k-1}}(x)=\min\{\phi(y_k)+k(x-y_{k}),\phi(y_{k-1})+(k-1)(x-y_{k-1})\},
$$
for $x\in [y_k,y_{k-1}]$, $|k|\leq M$. Note that it may happen that
$y_k=y_{k-1}$ for some $k$, but let
$$
\delta=\delta_\phi:=\min\{|y_k-y_{k-1}|: |y_k-y_{k-1}|>0,\ |k|\leq M\}.
$$
We will now need to transfer these points from $[0,1]$ to the grid
$\{0,1,\ldots,n\}$. Let
$$
i_k=\lfloor n y_k\rfloor,\quad k=M,\ldots,-M-1.
$$
Note that from the definition of $\delta$, we either have
$i_k=i_{k-1}$ or $i_{k-1}-i_k\geq \lfloor\delta n\rfloor\vee 1$.

Now, if we knew that $y_k=i_k/n$, for all $k$, then we would immediately conclude
from Lemma~\ref{lem:init-hat} that
$$
u(i,j)\geq n\,\widehat{\ell}_{y_k,y_{k-1}}(i/n),\quad i_k\leq i\leq
i_{k-1},\ c_\phi\lfloor \sqrt{n}\rfloor\leq j\leq m-c_\phi\lfloor \sqrt{n}\rfloor,
$$
with $c_\phi$ chosen so that $c_{\phi}\lfloor \sqrt{n}\rfloor\geq 4
\lfloor M/\delta\rfloor(\lfloor\sqrt{\delta n}\rfloor+1)$  (e.g.,
$c_\phi=(8\lfloor M/\delta\rfloor$ will do).

However, generally, the points $i_k/n$ are slightly shifted from
$y_k$, but we always have $|(i_k/n)-y_k|\leq 1/n$. Because of this, we
can write that
\begin{multline*}
u(i_k,j)\geq n\,\phi(i_k/n)\geq
n(\phi(y_k)-M/n)\\=n(\widehat\ell_{y_k,y_{k-1}}(y_k)-M/n)\geq n(\widehat{\ell}_{y_k,y_{k-1}}(i_k/n)-2M/n).
\end{multline*}
Thus, arguing as above with $(\widehat{\ell}_{y_k,y_{k-1}}(i/n)-2M/n)$
instead of $\widehat{\ell}_{y_k,y_{k-1}}(i/n)$, we conclude that
\begin{multline*}
  u(i,j)\geq n (\widehat{\ell}_{y_k,y_{k-1}}(i/n)-2M/n)\geq n\,\widehat \phi(i/n)-2M,\\*
  i_k\leq i\leq
i_{k-1},\ c_\phi\lfloor\sqrt{n}\rfloor\leq j\leq m-c_\phi\lfloor\sqrt{n}\rfloor,
\end{multline*}
for $m\geq 2c_\phi\lfloor\sqrt{n}\rfloor$, where we have used that
$\widehat\ell_{y_{k},y_{k-1}}(x)\geq \widehat \phi(x)$ for all $x\in[0,1]$, since
the lines with slopes $k$ and $k-1$ that form
$\widehat\ell_{y_{k},y_{k-1}}$ are supporting lines of the graph of $\widehat \phi$.
The constant $c_\phi$ above must be so that
$$
c_\phi\geq 4\left\lfloor\frac{Mn}{\lfloor\delta
    n\rfloor\vee 1}\right\rfloor\frac{\lfloor\delta
  n\rfloor+1}{\lfloor\sqrt n\rfloor}.
$$
Taking $c_\phi\geq \lceil 16M/\delta\rceil$ will do.

This completes the proof of the lemma.
\end{proof}

\section{Limiting Minorants}\label{sec:limiting-minorants}

Let $\Omega$ be a bounded open convex set in $\R^2$, a given
continuous $g:\partial\Omega\to\R$, extended continuously to a neighborhood of $\partial\Omega$. Recall that for
$h>0$ we denote
$$
\Omega^h=\Omega\cap h\Z^2,\quad \partial^h\Omega^h=\{x\in h\Z^2\setminus\Omega^h: |x-y|=h\text{ for some }y\in\Omega^h\}.
$$
Let also $\myoverbracket{u}^{\,h}_g:\Omega^h\cup\partial^h\Omega^h\to
h\Z$ be the least $h\Z$-valued discrete supersolution of the discrete Dirichlet
problem with boundary values $g$ (upper Perron solutions), see Sec.~\ref{sec:discr-valu-discr}.

In this section we assume that the boundary values $g$ are
$C^{1,1}$ and extended to all of $\R^2$. (Later we will approximate
an arbitrary continuous function on $\partial\Omega$ with such functions,
uniformly from below, see proof of
Proposition~\ref{prop:env-minor}). This regularity will allow us to construct a Lipschitz function $\Psi_g:\widebar{\Omega}\to \R$ that
will serve as a minorant for any discrete superharmonic function in
$\Omega^h$ with boundary values $u\geq g$ on $\partial^h\Omega^h$, up to an
error of size $O(h)$. In particular, this applies to the upper Perron
solutions $\myoverbracket{u}^{\,h}_g$ for the discrete-valued discrete
Dirichlet problem.

The construction is based on explicit barriers at every $x_0\in
\partial\Omega$. From global $C^{1,1}$ assumption on $g$, there is $L\geq 0$ such that
$$
|g(y)-g(x)-\nabla g(x)(y-x)|\leq \tfrac12 L|y-x|^2,\quad x,y\in \R^2.
$$
Next, for $x_0\in\partial\Omega$, let $\nu_{x_0}$ be an outward unit normal
at $x_0$ is the sense that $\Pi_{x_0}=\{y:\nu_{x_0}\cdot (y-x_0)=0\}$ is a
supporting plane to $\widebar\Omega$ at $x_0$ and
$$
\widebar{\Omega}\subset\{y:\nu_{x_0}\cdot(y-x_0)\leq 0\}.
$$
(Note that such $\nu_{x_0}$ might not be uniquely defined; in such
a case, just chose any such vector.) Let also $\tau_{x_0}$ be a unit vector orthogonal to
$\nu_{x_0}$. Then consider a coordinate system with the origin at
$x_0$ and the orthogonal basis $\{\tau_{x_0},\nu_{x_0}\}$ and let
$(t_{x_0},s_{x_0})$ be the respective coordinates:
$$
t_{x_0}(x)=\tau_{x_0}\cdot (x-x_0),\quad s_{x_0}(x)=\nu_{x_0}\cdot (x-x_0).
$$
We will also denote
$$
R=\diam(\widebar{\Omega}).
$$
With these conventions in place, for any $x_0\in\partial\Omega$, define the \emph{barriers}
$$
\psi_{x_0}(x)=g(x_0)+\nabla g(x_0)(x-x_0)-\tfrac12 L\left[t_{x_0}(x)^2-s_{x_0}(x)^2-2R s_{x_0}(x)\right],\quad x\in\R^2.
$$
\begin{lemma}
\label{lem:barriers}
For $x_0\in\partial\Omega$, we have that\mynobreakpar
\begin{enumerate}
\item[(i)] $\psi_{x_0}(x_0)=g(x_0)$
\item[(ii)]  $\psi_{x_0}(y_0)\geq g(x_0)-C_{R,L} h$ for
  $y_0\in\partial^h\Omega^h$ such that $|y_0-x_0|\leq h$, $0<h\leq 1$.
\item[(iii)]  
  $\psi_{x_0}(x)\leq g(x)$, for any $x\in \partial \Omega$.
\item[(iv)]
  $\psi_{x_0}(x)-C_{L,R}h \leq g(x)$, for any $x\in \partial^h \Omega^h$
  with $0<h\leq 1$.
\item[(v)] $\Delta^h \psi_{x_0}=\Delta \psi_{x_0}\equiv 0$ in $\R^2$.
\end{enumerate} 
\end{lemma}
\begin{proof}
Equality (i) is immediate. For (ii), we note that for any $x$
\begin{align*}
  g(x)&\leq g(x_0)+\nabla g(x_0)(x-x_0)+\tfrac12 L|x-x_0|^2\\
  &=g(x_0)+\nabla g(x_0)(x-x_0)+\tfrac12 L\left[t_{x_0}(x)^2+s_{x_0}(x)^2\right]
\end{align*}
and hence
\begin{align*}
  \psi_{x_0}(y_0)-g(y_0)\geq
  L\left[Rs_{x_0}(y_0)-t_{x_0}^2(y_0)\right]\geq -L(R+h)h\geq -L(R+1)h,
\end{align*}
as $|t_{x_0}(y_0)|,|s_{x_0}(y_0)|\leq h$, $0<h\leq 1$.

For (iii), we note that for any $x$
\begin{align*}
  g(x)&\geq g(x_0)+\nabla g(x_0)(x-x_0)-\tfrac12 L|x-x_0|^2\\
  &=g(x_0)+\nabla g(x_0)(x-x_0)-\tfrac12 L\left[t_{x_0}(x)^2+s_{x_0}(x)^2\right]
\end{align*}
and hence
\begin{align*}
g(x)-\psi_{x_0}(x)\geq -Ls_{x_0}(x)\left[R+s_{x_0}(x)\right]\geq 0,\quad x\in\widebar{\Omega}\supset\partial\Omega
\end{align*}
since
$$
-R=-\diam(\widebar{\Omega
})\leq s_{x_0}(x)\leq 0,\quad x\in\widebar{\Omega}.
$$
For (iv), the same computation as above yields
$$
g(x)-\psi_{x_0}(x)\geq -Ls_{x_0}(x)\left[R+s_{x_0}(x)\right]\geq
-Lh(R+h)\geq -L(R+1)h,
$$
for $x\in\partial^h\Omega^h$, as in that case $-R-h\leq s_{x_0}(x)\leq h$.

Finally, for (v), it is immediate to see that $\psi_{x_0}(x)$ is a harmonic quadratic
polynomial, as $\{\tau_{x_0},\nu_{x_0}\}$ is an orthogonal basis. The fact that also $\Delta^h \psi_{x_0}=0$ follows from
observation that second-order incremental quotients of quadratic
polynomials are constants and equal to the the corresponding second
order derivative. Thus, $\Delta^h \psi_{x_0}=\Delta \psi_{x_0}=0$.
\end{proof}

\begin{lemma}\label{lem:minorant0} For $\Omega$, $g$, and $\psi_{x_0}$, $x_0\in\partial\Omega$ as above, define
  $$
\Psi_g(x)=\sup_{x_0\in \partial\Omega} \psi_{x_0}(x),\quad x\in\R^2.
$$
Then $\Psi_g$ is locally Lipschitz in $\R^2$ with
$$
\Psi_g=g\quad\text{on }\partial\Omega,\quad |\Psi_g- g|\leq
C_{R,L}h\quad\text{on }\partial^h\Omega^h,
$$
and
$$
\Delta \Psi_g\geq 0\quad\text{in }\R^2,\quad \Delta^h\Psi_g\geq
0\quad\text{on }h\Z^2
$$
In particular, if
$u^h:\Omega^h\cup\partial^h\Omega^h\to \R$ is such that
$$
\Delta^h u^h\leq 0\quad\text{in }\Omega^h,\quad u^h\geq g\quad\text{on
}\partial^h\Omega^h,
$$
then
$$
u^h\geq \Psi_g-C_{R,L} h\quad\text{on
}\Omega^h\cup\partial^h\Omega^h.
$$
\end{lemma}
\begin{proof} Follows immediately from Lemma~\ref{lem:barriers}.
\end{proof}

\begin{corollary}\label{cor:lim-minor}\pushQED{\qed}
If $\myoverbracket{u}^{\,h}_g:\Omega^h\cup\partial^h\Omega^h\to h\Z$ is the upper Perron
  solution for the $h\Z$-valued discrete Dirichlet problem with
  boundary values $g\in C^{1,1}$, then
  \[
  \liminf_{h\to 0+}\inf_{\Omega^h} \left(\myoverbracket{u}^{\,h}_g-\Psi_g\right)\geq 0.\qedhere
  \]
\end{corollary}
The function $\Psi_g$ is what we would call a \emph{uniform limiting
  minorant} on $\Omega$. We will also need a slightly weaker notion.

\begin{definition} Given a continuous function $g$ in a neighborhood of
  $\partial\Omega$, we say that $\Phi:\Omega\to\R$ is a \emph{locally uniform
    limiting minorant} in $\Omega$ for boundary values $g$ if
$$
  \liminf_{h\to 0+}\inf_{K^h} \left(\myoverbracket{u}^{\,h}_g-\Phi\right)\geq 0,
$$
for any $K\Subset\Omega$. (Recall that we denote $K^h=K\cap h\Z^2$.)
\end{definition}

\section{Concavification of Limiting Minorants}\label{sec:impr-limit-minor}

In this section we establish a boosting strategy for Lipschitz locally
uniform limiting minorants on convex sets $\Omega$ of certain type,
which we call \emph{admissible}: if $\Phi$ is such a
minorant, then replacing $\Phi(\cdot,s)$ on all horizontal cross-section $I^s$ with its
integer-sloped concave envelope $\widehat{\Phi(\cdot,s)}$ produces  a
new Lipschitz locally uniform limiting minorant, and similarly for such replacements on verticals
cross-sections $J^t$.

\begin{definition} We will say that an open bounded convex set $\Omega$ is \emph{admissible} if
it can be represented as both
\begin{align*}
\Omega&=\{x\in\R^2:\alpha_2(x_1)<x_2<\beta_2(x_1),\ a_1<x_1<b_1\}\\
\Omega&=\{x\in\R^2:\alpha_1(x_2)<x_1<\beta_1(x_2),\ a_2<x_2<b_2\}
\end{align*}
where $\alpha_2,\beta_2:[a_1,b_1]\to\R$, $\alpha_1,\beta_1:[a_2,b_2]\to\R$ are
Lipschitz functions.
\end{definition}

For instance, any polygonal convex set is
admissible, but a ball is not.

Note that for the cross-sections $I^s$ and $J^t$ of admissible sets
$\Omega$ we will have
$$
I^s=[\alpha_1(s),\beta_1(s)],\ s\in[a_2,b_2],\quad
J^t=[\alpha_2(t),\beta_2(t)],\ t\in[a_1,b_1].
$$

\begin{lemma}\label{lem:improv-minor} Let $\Omega$ be an admissible convex set and
  $\Phi:\widebar{\Omega}\to\R$ a Lipschitz locally uniform limiting
  minorant in $\Omega$ for given boundary valued $g$ on $\partial\Omega$. Define
  $H_1[\Phi]:\widebar\Omega\to\R$ by replacing the restrictions
  $\Phi(\cdot,x_2):I^{x_2}\to \R$ with their integer-sloped concave envelopes
  $\widehat{\Phi(\cdot,x_2)}$ on $I^{x_2}$; namely,
  $$
  H_1[\Phi](x)=\widehat{\Phi(\cdot,x_2)}(x_1),\quad x\in\widebar{\Omega}.
  $$
Then, $H_1[\Phi]\geq \Phi$ is Lipschitz continuous on
$\widebar{\Omega}$ and is a locally
uniform limiting minorant in  $\Omega$ for the same boundary values $g$.

A similar conclusion holds also for 
$$
H_2[\Phi](x)=\widehat{\Phi(x_1,\cdot)}(x_2),\quad x\in\widebar{\Omega}.
$$
\end{lemma}

\begin{proof} The key to the proof is
  Lemma~\ref{lem:init-Lip}. Fix $\epsilon>0$ and choose arbitrary $s_0\in (a_2,b_2)$. Further,
choose a subinterval $I_0=[\alpha_1^0,\beta_1^0]\subset
(I^{s_0})^\circ$ such that
$$
\alpha_1^0-\epsilon <\alpha_1(s_0)<\alpha_1^0<\beta_1^0<\beta_1(s_0)<\beta_1^0+\epsilon
$$
We will also denote $\phi_0=\Phi(\cdot,s_0)|_{I_0}$.

\begin{figure}[t]
  \centering
  \begin{picture}(234,202)
    \put(0,0){\includegraphics[width=234pt]{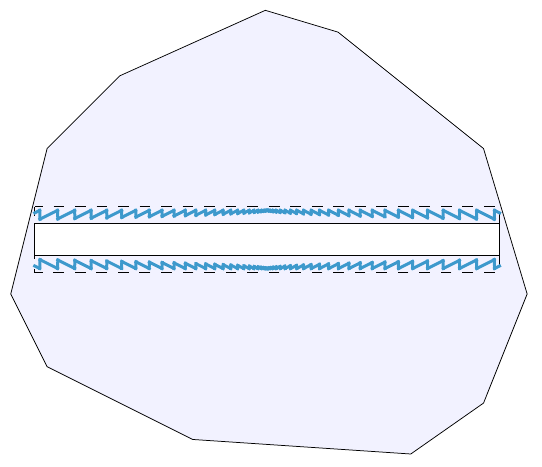}}
    \put(125,15){\small $\Omega$}
    \put(100,95){\small $R_0(\delta/2)$}
  \end{picture}
\caption{Application of Lemma~\ref{lem:init-Lip}, bumping the lower
  bound from $\phi_0-2\epsilon$ in $R_0(\delta)$ to
  $\widehat{\phi}_0-3\epsilon$ in $R_0(\delta/2)$. ``Sawtooth
  artifacts'' are confined to two strips of width $O(\sqrt{h})$ in
  $R_0(\delta)\setminus R_0(\delta/2)$.}
\label{fig:OmegaRdelta}
\end{figure}

Next, there exists $\delta>0$
such that the rectangle
$$
R_0(\delta)=I_0\times[s_0-\delta,s_0+\delta]\subset \Omega.
$$
Moreover, taking $\delta<\delta_\epsilon$, we can guarantee
by the Lipschitz regularity of $\Phi$ that
$$
\Phi(t,s)\geq \phi_0(t)-\epsilon,\quad (t,s)\in R_0(\delta).
$$
Since $\Phi$ is a locally uniform limiting minorant, we will then have
$$
\myoverbracket{u}^{\,h}_g(t,s)\geq \phi_0(t)-2\epsilon,\quad (t,s)\in R_0(\delta)\cap h\Z^2
$$
for $0<h<h_{\epsilon,R_0(\delta)}$. Thus, we can now apply Lemma~\ref{lem:init-Lip} to a translate of the
function $u(i,j)=\frac1h (\myoverbracket{u}^{\,h}_g(hi,hj)+2\epsilon)$ with
$\phi(x)=(\tilde{\beta}_1^0-\tilde{\alpha}_1^0)^{-1}\phi_0(\tilde{\alpha}_1^0+x(\tilde{\beta}_1^0-\tilde{\alpha}_1^0))$,
$t\in[0,1]$, $\tilde{\alpha}_1^0=h\lceil\alpha_1^0/h\rceil$, and $\tilde{\beta}_1^0=h\lfloor\beta_1^0/h\rfloor$
 to conclude that on slightly
narrower rectangle (free of ``sawtooth artifacts'')
$$
\myoverbracket{u}^{\,h}_g(t,s)\geq \widehat \phi_0(t)-2\epsilon-C_{\phi_0}h,\quad (t,s)\in R_0(\delta-C_{\phi_0}\sqrt{h})\cap h\Z^2,
$$
where $\widehat{\phi}_0$ is the integer-sloped concave envelope of $\phi_0$ on
$I_0$. Thus,
we will have
$$
\myoverbracket{u}^{\,h}_g(t,s)\geq \widehat{\phi}_0(t)-3\epsilon,\quad (t,s)\in R_0(\delta/2)\cap h\Z^2,
$$
for $0<h<h_{\epsilon,\delta,\phi_0,R_0(\delta)}$. We next claim that
$$
\widehat{\phi}_0(t)\geq \widehat{\Phi(\cdot,s)}(t)-M\epsilon,\quad (t,s)\in R_0(\delta/2),
$$
with $M$ depending on Lipschitz constants of $\Phi$, and functions $\alpha_1$,
$\beta_1$ defining $\Omega$. Indeed, first, if we take $\delta<\epsilon$, we will have
$$
\alpha_1^0-M_{\Omega}\epsilon <\alpha_1(s)<\alpha_1^0,\quad \beta_1^0<\beta_1(s)<\alpha_2^0+M_{\Omega}\epsilon,
$$
by admissibility assumption on $\Omega$.
Then, we notice that $\widehat{\phi}_0$ itself is $M_\Phi$-Lipschitz and thus we can
extend it outside $I_0$ with affine function of slopes $\pm M_\Phi$ (assuming
$M_\Phi\in\N$ without loss of generality), and it will remain
integer-sloped concave. Then,
$$
\widehat\phi_0(t)+(2M_\Omega+1)
M_\Phi\epsilon\geq \Phi(t,s),\quad(t,s)\in R_0(\delta/2),
$$
implying our claim. Thus, we can conclude that 
$$
\myoverbracket{u}^{\,h}_g(t,s)\geq H_1[\Phi](t,s)-M\epsilon,\quad (t,s)\in R_0(\delta/2)\cap h\Z^2,
$$
for $M=M_{\Phi,\Omega}$ and
$0<h<h_{\epsilon,\delta,\phi_0,R_0(\delta)}$. Now, if $K\Subset
\Omega$, covering with finitely many open rectangles $R_0(\delta/2)^\circ$ we can therefore guarantee that
$$
\myoverbracket{u}^{\,h}_g\geq H_1[\Phi]-M\epsilon,\quad \text{on } K\cap h\Z^2,
$$
for $0<h<h_{\epsilon,\Phi,K}$, with $M=M_{\Phi,\Omega}$. Thus,
$H_1[\Phi]$ is a locally uniform limiting minorant.

Finally, it remains to show that $H_1[\Phi]$ is Lipschitz on
$\widebar{\Omega}$. First, by construction, we have that
$H_1[\Phi]$ is $M_\Phi$-Lipschitz in $x_1$-variable. Next, arguing as above for
$\phi_0$, we can show that
$$
\widehat{\Phi(\cdot,s_1)}(t)+M_{\Phi,\Omega}|s_1-s_2|\geq \Phi(t,s_2),\quad t\in I^{s_2}
$$
with $\widehat{\Phi(\cdot,s_1)}$ extended beyond $I^{y_1}$ as an
affine function with slopes $\pm M_\Phi$, and
$M_{\Phi,\Omega}=(2M_\Omega+1)M_\Phi$, implying that
$$
\widehat{\Phi(\cdot,s_1)}(t)+M_{\Phi,\Omega}|s_1-s_2|\geq \widehat{\Phi(\cdot,s_2)}(t),\quad t\in I^{s_2},
$$
$s_1,s_2\in (a_2,b_2)$, thus establishing that  $H_1[\Phi]$ is
$M_{\Phi,\Omega}$-Lipschitz in $x_2$-variable as well. Thus,
$H_1[\Phi]$ is Lipschitz. Note that the
condition that $\Omega$ is admissible is important here. This complete the proof of the lemma.
\end{proof}

We then successively apply the procedure above by
alternating $x_1$ and $x_2$ directions.

\begin{proposition}[Concavification process]\label{prop:conc-proc} Let $\Omega$ be an admissible convex set and
  $\Phi_0:\widebar{\Omega}\to\R$ a Lipschitz locally uniform minorant
    in $\Omega$. Then consider the sequence
  $\Phi_n$, $n=0,1,2,\ldots$, obtained by successively
  applying the operators $H_1$ and $H_2$:
  $$
  \Phi_1=H_1[\Phi_0],\
  \Phi_2=H_2[\Phi_1],\ \ldots\ \Phi_{2k}=H_2[\Phi_{2k-1}],\
  \Phi_{2k+1}=H_1[\Phi_{2k}],\ \ldots\ .
  $$
  Then $\Phi_n$ is a nondecreasing sequence of Lipschitz locally
  uniform limiting minorants in $\Omega$ and let
  $$
  \Phi^*(x)=\lim_{n\to\infty}\Phi_n(x),\quad x\in\widebar{\Omega}.
  $$
  The following properties hold:
  \begin{enumerate}
    \item[(i)] The convergence $\Phi_n\nearrow \Phi^*$ is locally
      uniform in $\Omega$ and consequently $\Phi^*$ is a locally uniform minorant in $\Omega$.
    \item[(ii)] $\Phi^*\in \widehat{\L}_M(\Omega')$ for any open
      convex $\Omega'\Subset \Omega$ with some
      $M=M_{\Omega',\Omega,\Phi_0}$ and in fact,
      $$
      \Phi^*(x)=\widehat{\Phi}_0(x),\quad x\in \Omega,
      $$
where $\widehat{\Phi}_0$ is the integer-sloped concave envelope of
$\Phi_0$ on $\widebar{\Omega}$
\addtolength{\multlinegap}{6em}%
\begin{multline*}
  \widehat{\Phi}_0(x):=\inf_{m\in \Z^2}
(m\cdot x+c_{m}),\quad x\in\widebar{\Omega},\\ c_{m}=\sup_{y\in
  \widebar{\Omega}}(\Phi_0(y)-m\cdot y).
\end{multline*}
\addtolength{\multlinegap}{-6em}%
\end{enumerate}
\end{proposition}

\begin{figure}[t]
  \centering
\makebox[\textwidth][c]{
  \begin{picture}(399,221)
    \put(0,0){\includegraphics[width=399pt]{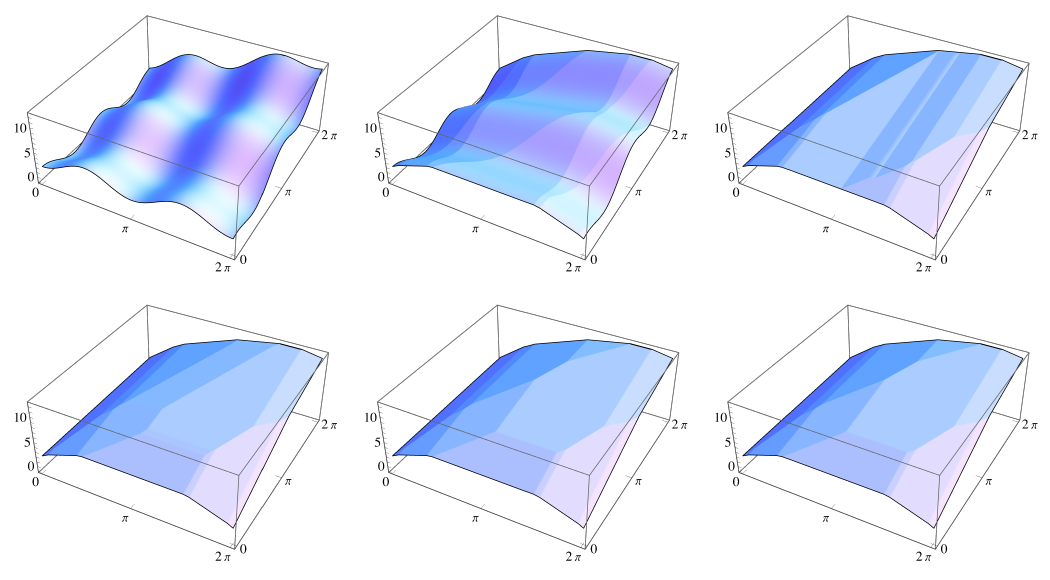}}
    \put(68,215){\tiny  $\Phi_0$}
    \put(202,215){\tiny $\Phi_1=H_1[\Phi_0]$}
    \put(336,215){\tiny $\Phi_2=H_2[\Phi_1]$}
    \put(68,105){\tiny  $\Phi_3=H_1[\Phi_2]$}
    \put(202,105){\tiny $\Phi_4=H_2[\Phi_3]$}
    \put(336,105){\tiny $\Phi_5=H_1[\Phi_4]$}
  \end{picture}}
\caption{Successive integer-sloped concavifications in $x_1$ and $x_2$
  variables, illustrated for $\Phi_0(x_1,x_2)=3\sin^2x_1+3\cos^2x_2+x_1x_2/4$ on $\Omega=[0,2\pi]^2$.}
\label{fig:concavification}
\end{figure}
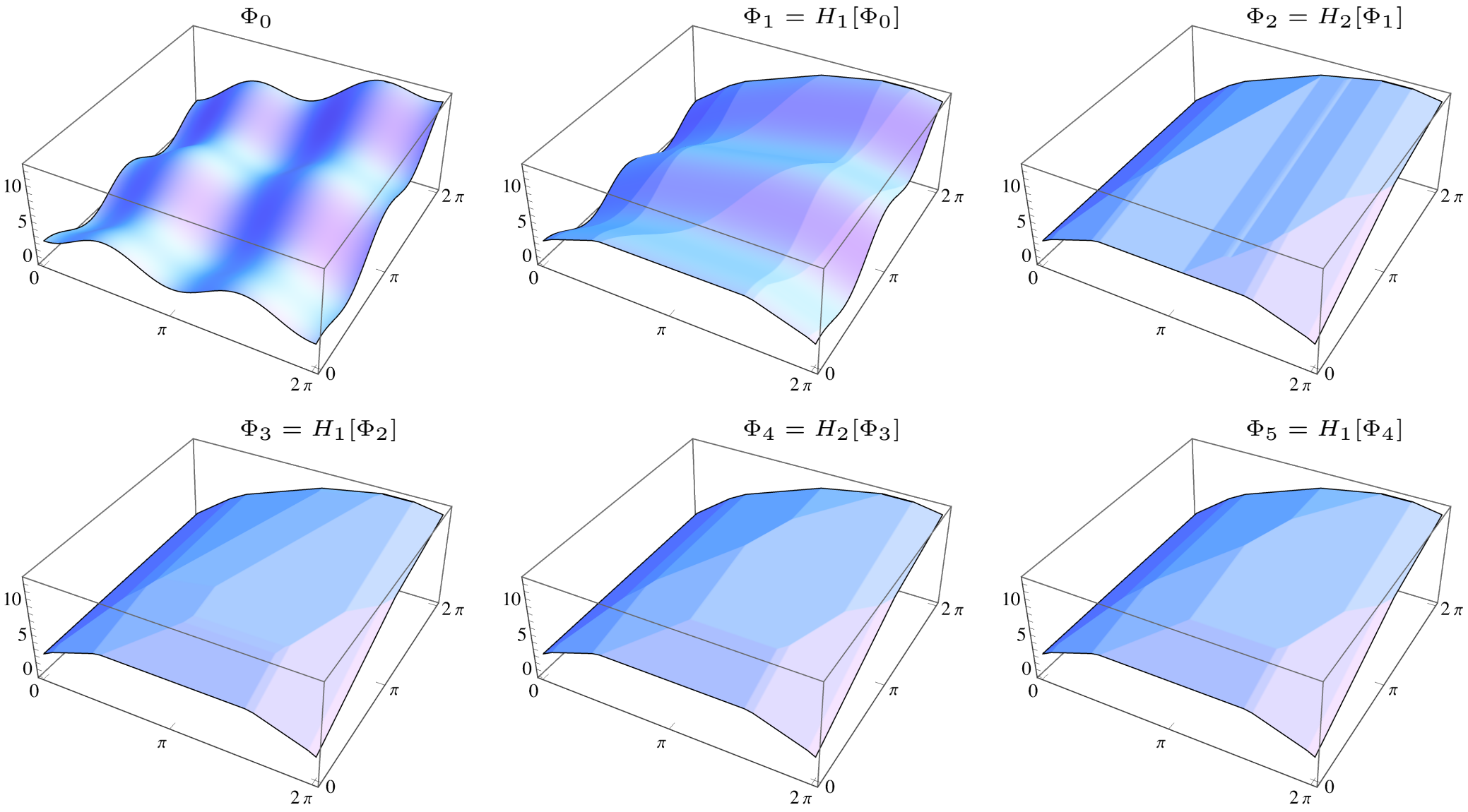

\begin{remark} For the values of $\Phi^*$ on $\partial\Omega$, we only
  know that $\Phi_0\leq\Phi^*\leq \widehat{\Phi}_0$ on $\partial\Omega$,
  and in fact, we may have a strict inequality
  $\Phi_0(x)<\widehat{\Phi}_0(x)$ at some $x\in\partial\Omega$.
\end{remark}

\begin{proof} We first note that if $M=\|\Phi_0\|_{L^\infty(\widebar
    \Omega)}$ then
  $$
  |\Phi_n(x)|\leq M\quad\text{for all } x\in\widebar{\Omega}, \ n\in\N,
  $$
since the concavification operators $H_1$ and $H_2$ will preserve the
bound.

Next, let $\Omega'\Subset\Omega$ be a convex subdomain and
$\delta=\dist(\Omega',\partial\Omega)>0$. We then claim that
$$
|\Phi_{2k+1}(t_1,s)-\Phi_{2k+1}(t_2,s)|\leq
2(M/\delta)|t_1-t_2|,\quad\text{for }(t_1,s), (t_2,s)\in \Omega'.
$$
Indeed, this follows directly from the fact $\Phi_{2k+1}(\cdot,s)$ are
concave and bounded by $M$ on $I^s=[\alpha_1(s),\beta_1(s)]$, as we
will have $$ \alpha_1(s)+\delta\leq t_1,t_2\leq \beta_1(s)-\delta.$$
Similarly, we have that
$$
|\Phi_{2k}(t,s_1)-\Phi_{2k}(t,s_2)|\leq
2(M/\delta)|s_1-s_2|,\quad\text{for }(t,s_1), (t,s_2)\in \Omega'.
$$
Passing to the limit, in both inequalities, we will then obtain that
\begin{align*}
|\Phi^*(t_1,s)-\Phi^*(t_2,s)|&\leq 2(M/\delta)|t_1-t_2|,\quad\text{for }(t_1,s), (t_2,s)\in \Omega',\\*
|\Phi^*(t,s_1)-\Phi^*(t,s_2)|&\leq
2(M/\delta)|s_1-s_2|,\quad\text{for }(t,s_1), (t,s_2)\in \Omega'.
\end{align*}
Thus, $\Phi^*$ is Lipschitz on $\widebar{\Omega'}$. Then, the classical Dini's
theorem on monotonically converging sequences of continuous functions to
a continuous limit on compacts implies that
the convergence $\Phi_n\to\Phi^*$ is uniform on
$\widebar{\Omega'}$. This then immediately implies the property (i)
in the statement of the lemma.

Next, the preservation of one-dimensional classes
$\widehat{\L}_M$ under limits Proposition~\ref{prop:LM-closed} implies that
$\Phi^*\in\widetilde{\L}_{2(M/\delta)}(\widebar{\Omega'})$. We
then use a crucial fact proved in Theorem~\ref{thm:1d-conc-2d-conc} (which, recall, is completely false for
non-integer-sloped concave functions) that
$$
\widetilde{\L}_{2(M/\delta)}(\widebar{\Omega'})=\widehat{\L}_{2(M/\delta)}(\widebar{\Omega'})
$$
to conclude that
$\Phi^*\in\widehat{\L}_{2(M/\delta)}(\widebar{\Omega'})$. Since
this holds for any $\Omega'\Subset \Omega$, we also deduce that $\Phi^*$
is concave in all of $\Omega$.

Finally, we show that $\Phi^*=\widehat{\Phi}_0$ in $\Omega$. For $x_0\in\Omega$
choose $\Omega'\Subset\Omega$ that contains $x_0)$. Since $\Phi^*$
is concave, there exists 
a supporting affine function $\ell$ for $\Phi^*$ at $x_0$:
$$
\ell(x_0)=\Phi^*(x_0),\quad \ell(x)\geq\Phi^*(x),\quad x\in\Omega.
$$
Further, since
$\Phi^*\in\widehat{\L}_{2(M/\delta)}(\widebar{\Omega'})$, we can take
$\ell$ to be integer-sloped, i.e.,
$$
\ell(x)=m\cdot x+c,\quad m\in\Z^2.
$$
Next, we have $\ell(x)\geq \Phi^*(x)\geq \Phi_0(x)$ on
$\Omega$. Note that by continuity of both $\ell$ and $\Phi_0$, the
inequality $\ell\geq \Phi_0$ extends to $\widebar{\Omega}$ and
implies that
$\ell\geq \widehat{\Phi}_0$ on $\widebar{\Omega}$. In
particular,
$$
\Phi^*(x_0)=\ell(x_0)\geq \widehat{\Phi}_0(x_0).
$$
Thus,
$$
\Phi^*(x)\geq \widehat{\Phi}_0(x),\quad x\in \Omega.
$$
On the other hand, we know that $\Phi_0\leq\widehat{\Phi}_0$ and if
$\Phi_n\leq \widehat{\Phi}_0$ on $\widebar{\Omega}$ for some
$n=0,1,2,\dots,$ then also
$$
\Phi_{n+1}=H_{i}[\Phi_{n}]\leq
H_{i}[\widehat{\Phi}_0]=\widehat{\Phi}_0,\quad i=1,2,
$$
implying that $\Phi_n\leq \widehat{\Phi}_0$ for all $n$ on
$\widebar{\Omega}$, and subsequently that
$\Phi^*\leq \widehat{\Phi}_0$ on $\Omega$. Hence, $\Phi^*=\widehat{\Phi}_0$
on $\Omega$.
\end{proof}

\begin{corollary}\label{cor:env-minor}  Let $\Omega$ be an admissible convex set and
  $\Phi_0:\widebar{\Omega}\to\R$ a Lipschitz locally uniform limiting
  minorant in $\Omega$. Then the integer-sloped concave envelope
  $\widehat{\Phi}_0$ of $\Phi_0$ on $\widebar{\Omega}$ is also a locally
  uniform limiting minorant in $\Omega$.\qed
\end{corollary}

\section{Proof of Main Result}\label{sec:proof-main-result}

In this section we complete the proof of our main
result. We start with an approximation argument to remove the
assumptions of $C^{1,1}$
regularity of $g$ and the admissibility of the convex
domain $\Omega$ used in the preceding sections.

\begin{proposition}\label{prop:env-minor} Let $\Omega$ be an open
  bounded convex set and                     
  $g:\partial\Omega\to \R$ continuous. Let
\addtolength{\multlinegap}{6em}%
\begin{multline*}
  \widehat{g}(x):=\inf_{m\in \Z^2}
(m\cdot x+c_{m}),\quad x\in\widebar{\Omega},\\ c_{m}=\sup_{y\in
  \partial\Omega}(g(y)-m\cdot y)
\end{multline*}
\addtolength{\multlinegap}{-6em}%
be the integer-sloped concave envelope of $g$. Then $\widehat g$ is a locally
uniform limiting minorant in $\Omega$.
\end{proposition}

\begin{proof} Extend $g$ continuously to $\R^2$ and let $g_\epsilon$
  be a globally $C^{1,1}$ functions such that
  $$
  g-\epsilon\leq g_\epsilon\leq g\quad\text{ in a neighborhood of
  }\partial\Omega.
  $$
Then, $\Psi_{g_\epsilon}$ is a limiting minorant on
  $\widebar{\Omega}$ for boundary values $g\geq g_\epsilon$ by Lemma~\ref{lem:minorant0}. Next, let $\Omega_n$ be a sequence of nested
  increasing admissible open convex sets (e.g.,\ polygons) exhausting
  $\Omega$:
  $$
\widebar{\Omega}_{n}\subset\Omega_{n+1},\ n\in\N,\quad \bigcup_{n\in\N}\Omega_n=\Omega.
  $$
Let then $\Psi_n=\widehat{\Psi}_{g_\epsilon,\overline{\Omega}_n}$ be
  the integer-sloped envelope of $\Psi_{g_\epsilon}$ on
  $\overline{\Omega}_n$. Then, $\Psi_n$ is a locally uniform limiting
  minorant in $\Omega_n$ for boundary values $\Psi_{g_\epsilon}$ on $\partial\Omega_n$. Besides $\Psi_n$ is a increasing sequence, bounded by
  $M=\|g\|_{L^\infty(\partial\Omega)}$ and thus, the limit
  $$
\Psi^*(x)=\lim_{n\to \infty}\Psi_n(x),
$$
exists for any $x\in\Omega$. We now claim that the convergence
above is locally uniform on compact subsets of $\Omega$. Indeed, if
$K\Subset\Omega$ and $\delta=\dist(K,\partial\Omega)$,
then in fact $K\subset \Omega_n$ for $n\geq N_K$ and in fact
$\dist(K,\partial\Omega_n)>\delta/2$. Then, from
the boundedness and concavity of $\Psi_n$, we will have that $\Psi_n$ is
$4(M/\delta)$-Lipschitz on $K$, implying that the limit $\Psi^*$ is also
$4(M/\delta)$-Lipschitz there. Then, invoking Dini's theorem, we see
that the convergence $\Psi_n\nearrow\Psi^*$ is uniform on $K$.

It is now immediate to see that $\Psi^*$ is a locally uniform limiting
minorant in $\Omega$ for boundary values $g$. Indeed, for any
$K\Subset\Omega$ and $\eta>0$,
$$
\myoverbracket{u}^{\,h}_g+\eta\geq \myoverbracket{u}^{\,h}_{g_\epsilon}+\eta\geq
\Psi_{g_\epsilon}\quad\text{on }\Omega^h.
$$
for $0<h<h_{\eta,\Omega,g_\epsilon}$, by
Lemma~\ref{lem:minorant0}. Now, choose $n$ large so that $K\Subset\Omega_n$
and $\Psi_n\geq \Psi^*-\eta$ on $K$. Since $\Psi_n$ is a locally uniform limiting minorant in $\Omega_n$ for
boundary values $\Psi_{g_\epsilon}$, we will have that
$$
\myoverbracket{u}^{\,h}_g+\eta\geq \Psi_n-\eta\geq \Psi^*-2\eta\quad\text{on }K\cap h\Z^2
$$
for small $h>0$. Since $\eta>0$ is arbitrary, we therefore conclude
that $\Psi^*$ is a locally uniform limiting
minorant in $\Omega$ for boundary values $g$.

Further, arguing as in the proof of Proposition~\ref{prop:conc-proc}, we can see that $\Psi^*=\widehat
\Psi_{g_\epsilon}\geq\widehat
g_{\epsilon}\geq \widehat g-\epsilon$ in $\Omega$. Thus,
$\widehat{g}-\epsilon$
is a locally uniform minorant in $\Omega$ for boundary values $g$ and
since $\epsilon>0$ is arbitrary, $\widehat g$ itself is a locally uniform
minorant in $\Omega$.
\end{proof}

\begin{theorem}[Main Result]\label{thm:main-full}
  Let $\Omega$ be open bounded convex set in $\R^2$ and
  $g:\partial\Omega\to\R$ a continuous function, extended continuously to a
  neighborhood of $\partial\Omega$. For small $h>0$, let
  $\myoverbracket{u}^{\,h}_g:\Omega^h\cup\partial^h\Omega^h\to h\Z$ the least $h\Z$-valued function such that
  $$
  \Delta^h\myoverbracket{u}^{\,h}_g\leq 0\quad\text{in }\Omega^h,\quad \myoverbracket{u}^{\,h}_g\geq g\quad\text{on }\partial^h\Omega^h.
  $$
  Then, for any compact $K\Subset \Omega$,
  $$
\lim_{h\to 0+}\sup_{K^h}\left|\myoverbracket{u}^{\,h}_g-\widehat g\right|=0,
$$
where $\widehat g$ is the integer-sloped concave envelope of $g$ on $\partial\Omega$.
\end{theorem}
\begin{proof} By Proposition~\ref{prop:env-minor} we already know that
$$
  \liminf_{h\to 0+}\inf_{K^h}\left(\myoverbracket{u}^{\,h}_g-\widehat g\right)\geq0,
$$
thus we only need to establish the limiting bound from above:
$$
  \limsup_{h\to 0+}\sup_{K^h}\left(\myoverbracket{u}^{\,h}_g-\widehat g\right)\leq 0.
$$
Consider now the representation
$$
\widehat g(x)=\inf_{m\in\Z^2}(m\cdot x+c_{m}),\quad x\in\Omega.
$$
Since $\widehat g$ is concave and bounded in $\Omega$ and
$K\Subset\Omega$, then for $M=M_{g,K,\Omega}$ we have that
$$
\widehat g(x)=\widehat{g}_M(x):=\min_{\substack{m\in\Z^2\\|m|\leq M}}(m\cdot x
+c_{m}),\quad x\in K.
$$
Let us modify the coefficients $c_{m}$ slightly by considering
$\tilde{c}_{m}=h\lceil c_{m}/h\rceil\in h\Z$. Then
$$
c_{m}\leq \tilde{c}_{m}\leq c_{m}+h. 
$$
Moreover,
$$
\widetilde{g}_M(x)=\min_{\substack{m\in\Z^2\\|m|\leq M}}(m\cdot x +\tilde{c}_{m})+Mh+h\lceil\omega_g(h)/h\rceil
$$
will be $h\Z$-valued discrete superharmonic on $\widebar{\Omega}$
with $\widetilde{g}_M\geq g$ on $\partial^h\Omega^h$, where $\omega_g(h)$
is the modulus of continuity of $g$. The correction terms
$Mh+h\lceil\omega_g(h)/h\rceil$ were added to compensate for the fact
that the boundary points $x\in\partial^h\Omega^h$ are not
$\partial\Omega$ but are on distance at most $h$ from some
$x_0\in\partial\Omega$, implying that
$$
\widehat g_M(x)\geq \widehat g_M(x_0)-Mh\geq g(x_0)-Mh\geq g(x)-Mh-\omega_g(h).
$$
From the minimality of $\myoverbracket{u}^{\,h}_g$ we then have, $\myoverbracket{u}^{\,h}_g\leq \widetilde{g}_M$ on $\Omega^h\cup\partial^h\Omega^h$ and letting $h\to 0+$, we
obtain that
$$
\limsup_{h\to 0+}\sup_{\Omega^h} \left(\myoverbracket{u}^{\,h}_g-\widehat{g}_M\right)\leq 0.
$$
Then, recalling that $\widehat g=\widehat g_M$ on $K$, we conclude 
$$
\limsup_{h\to 0+}\sup_{K^h} \left(\myoverbracket{u}^{\,h}_g-\widehat{g}\right)\leq 0.
$$
This establishes that
$$
\lim_{h\to 0+}\sup_{K^h}\left|\myoverbracket{u}^{\,h}_g-\widehat g\right|=0,
$$
for any $K\Subset \Omega$ and completes the proof of the theorem.
\end{proof}

\section{Higher dimensions}\label{sec:higher-dimensions}

In this concluding section of the paper, we discuss the proof of
Conjecture~\ref{conj:main} in higher dimensions. By analyzing the
proof in dimension $d=2$, one can see that the only part 
of the proof that strongly relies on the dimension is the ``sawtooth
induction'' part of Sec.~\ref{sec:sawtooth-induction}, preceding
Lemma~\ref{lem:init-lin}. In fact, if we have a weaker form of that
lemma in higher dimensions, then Conjecture~\ref{conj:main} will
follow. More specifically, we need the following result.

\begin{figure}[t]
  \centering
  \begin{picture}(250,175)
    \put(0,0){\includegraphics[width=250pt]{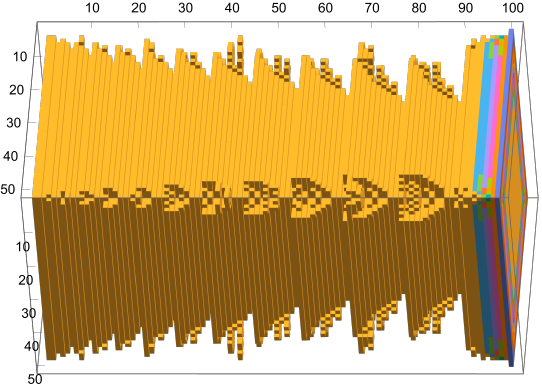}}
  \end{picture}
\caption{Graphical representation of $D_1 u(i,j)=u(i+1,j)-u(i,j)$, $j=(j_1,j_2),$ for
  the least discrete superharmonic function
  $u:\{0,\ldots,n\}\times\{0,\ldots,m\}^2\subset \Z^3\to \Z$ with $u(n,\cdot)\geq
N$, for $n=N=100$, $m=50$. The orange cubes correspond to value $1$, while
the empty cubes correspond to value $0$, and the other colored cubes
correspond to the other nonzero values of $D_1u$. The sawtooth-like
pattern is observable in this profile, similar to $d=2$, but it does
have a secondary artifact built-up in the corners of cross-sections.}
\label{fig:sawtooth-3d}
\end{figure}

\begin{conjecture}\label{conj:init-lin-high-d} Let $u:\{0,1,\ldots,n\}\times
  \{0,1,\ldots,m\}^{d-1}\to \mathbb{Z}$, $d\geq 2$, be
discrete superharmonic. Suppose also that 
\begin{itemize}
\item $u$ is nonnegative,
\item $u(n,j)\geq N$ for $j\in\{0,1,\ldots,m\}^{d-1}$ for some $N\in \N$.
\end{itemize}
Then, there exists $m_n=m_n^{(d)}=o(n)$ as $n\to\infty$ such that if $0\leq N\leq
n$, then
$$
u(i,j)\geq i\wedge N\quad\text{for }(i,j)\in
\{0,\ldots,n\}\times\{m_n,\ldots, m-m_n\}^{d-1},
$$
provided $m\geq 2m_n$.
\end{conjecture}
This conjecture holds in dimension $d=2$ with
$m_n=m_n^{(2)}=\lfloor\sqrt{2n}\rfloor +1$, as a particular case of
Lemma~\ref{lem:init-lin} with $K=0$. Numerical
experimentation suggests that this result is likely correct in higher
dimensions as well, however,
the transitional region appears more complicated (see
Fig.~\ref{fig:sawtooth-3d} for $d=3$). It is possible that a more
combinatorially involved induction argument, similar to the one for
$d=2$, can be used in higher dimensions.
It is also quite plausible that $m_n^{(d)}=O(\sqrt{n})$ for all
dimensions $d\geq 2$.

\begin{theorem}\label{thm:dim-d-reduct} For any dimension
  $d\geq 2$,
  Conjecture~\ref{conj:init-lin-high-d} implies
  Conjecture~\ref{conj:main}.
\end{theorem}
\begin{proof} Since many of the arguments in the proof are nearly
  identical to that of Conjecture~\ref{conj:main} in the
  two-dimensional case, we will only give a brief outline of the main differences.

\medskip\noindent
\emph{Step 1.} If Conjecture~\ref{conj:init-lin-high-d} is valid, by
iterating it instead of Lemma~\ref{lem:init-lin} with $K=0$ in
dimension $d=2$, precisely as in the proofs of
Lemma~\ref{lem:init-lin} (with arbitrary $K$), Lemmas~\ref{lem:init-const}, \ref{lem:init-hat}, \ref{lem:init-Lip}, we can
prove their generalizations in the higher-dimensional setting. In
particular, we will obtain the following version of
Lemma~\ref{lem:init-Lip}:

\begin{lemma}\label{lem:init-Lip-high-d} Let $\phi:[0,1]\to\mathbb{R}$ be
  $M$-Lipschitz on $[0,1]$ for $M\in\N\cup\{0\}$ and $\widehat
  \phi\in\widehat{\L}_M([0,1])$ its
  integer-slopped concave envelope on $[0,1]$.

Let $u:\{0,1,\ldots,n\}\times \{0,1,\ldots,m\}^{d-1}\to \mathbb{Z}$ be
discrete superharmonic and suppose that
$$
u(i,j)\geq n\,\phi(i/n),\quad i=0,1,\ldots,n,\ j\in\{0,1,\ldots, m\}^{d-1}.
$$
Then, there exists a constant $c_\phi=c_\phi^{(d)}\in \N$, depending on
$\phi$ and the dimension $d$, such that if $m\geq 2c_\phi m_n$ with
$m_n$ as in Conjecture~\ref{conj:init-lin-high-d}, then 
$$
u(i,j)\geq n\,\widehat \phi(i/n)-2M,\quad i=0,1,\ldots,n,\ j\in
(c_\phi m_n,\ldots,
m-c_\phi m_n)^{d-1}.
$$
\end{lemma}

\medskip\noindent
\emph{Step 2.} The next ingredient is the construction of a Lipschitz
minorant as in Sec.~\ref{sec:limiting-minorants}, which is virtually
identical in higher dimensions with minimal changes in the definition
of barriers $\psi_{x_0}$ to account for more tangential directions in
the supporting plane at $x_0\in\partial\Omega$. Namely, we should
define
$$
\psi_{x_0}(x)=g(x_0)+\nabla g(x_0)(x-x_0)-\tfrac12 L\left[t_{x_0}(x)^2-(d-1)s_{x_0}(x)^2-dRs_{x_0}(x)\right],
$$
where $s_{x_0}=\nu_{x_0}\cdot(x-x_0)$ and
$t_{x_0}(x)^2=|x-x_0|^2-s_{x_0}(x)^2$. Note that $\psi_{x_0}$ is still
quadratic, harmonic, and thus also discrete-harmonic on $h\Z^d$.

\medskip\noindent
\emph{Step 3.} By considering the appropriate class of admissible convex
sets as in Sec.~\ref{sec:impr-limit-minor}, which includes convex
polygonal sets (polyhedra) we can establish a version of Lemma~\ref{lem:improv-minor} on the improvement of
Lipschitz locally uniform limiting minorants by defining the operators
$$
H_i[\Phi](x)=\reallywidehat{\Phi(x_1,\ldots, x_{i-1},\cdot, x_{i+1},\ldots,
  x_d)}(x_i),\quad i=1,\ldots, d
$$
that replace the restrictions of $\Phi$ to the one-dimensional
cross-sections of $\widebar\Omega$ in the coordinate direction $e_i$ by
their integer-sloped concave envelopes. The proof that $H_i[\Phi]$ is
still a locally uniform limiting minorant will now be based on
Lemma~\ref{lem:init-Lip-high-d}.

Next, a version of Proposition~\ref{prop:conc-proc} will follow by
successively applying the directional concavification operators $H_1$, $H_2$,
\ldots, $H_d$ to a Lipschitz locally uniform limiting minorant $\Phi_0$:
$$
\Phi_{kd+r+1}=H_r[\Phi_{kd+r}],\quad k=0,1,2,\ldots,\ r=0,1,\ldots,d-1.
$$
The constructed monotone sequence $\Phi_n$ of minorants will then
converge to a locally uniform limiting minorant $\Phi^*$ in $\Omega$. The equality $\Phi^*=\widehat{\Phi}_0$ in $\Omega$
will follow the same way as in dimension $d=2$ from a version of
Theorem~\ref{thm:1d-conc-2d-conc} below.

\begin{theorem}\label{thm:1d-conc-joint-conc}
Let $\Omega$ be a bounded
  open convex set in $\R^d$ and $M\geq 1$. Then $\widetilde\L_M(\widebar\Omega)=\widehat\L_M(\widebar\Omega)$.
\end{theorem}
The classes $\widetilde\L_M(\widebar\Omega)$ and
$\widehat\L_M(\widebar\Omega)$ here are defined as follows.

A function $U:\widebar{\Omega}\to \R$ is in class
$\widetilde\L_M(\widebar\Omega)$
if it is $M$-Lipschitz on $\widebar{\Omega}$ and that its restriction
to any nonempty one-dimensional cross-section of $\widebar \Omega$ in
the $i$-th coordinate directions 
$I_i^{t_1,\ldots,t_{i-1},t_{i+1},\ldots, t_d}=\{s:
(t_1,\ldots,t_{i-1},s,t_{i+1},\ldots, t_d)\in\widebar
\Omega\}$,  $i=1,2,\dots,d$, is in the one-dimensional class
$\widehat\L_M(I_i^{t_1,\ldots,t_{i-1},t_{i+1},\ldots, t_d})$.

The
class $\widehat\L_M(\widebar\Omega)$ is defined as the class of
functions $U:\widebar{\Omega}\to \R$ admitting the representation
$$
U(x)=\min_{\substack{m\in\Z^d\\|m|\leq M}}(m\cdot x+c_m),\quad x\in\widebar\Omega.
$$
\begin{proof}[Proof of Theorem~\ref{thm:1d-conc-joint-conc}]
The proof is by induction in $d$ and is very similar to that of
Theorem~\ref{thm:1d-conc-2d-conc}, so we only indicate the required
modifications.

The proof will follow once we show that given $x^0\in\Omega$ there
exists a supporting affine function $L(x)=m\cdot x+c_m$ at $x^0$
with $m\in\Z^d$, $|m|\leq M$, such that
$$
U\leq L\quad\text{in }B_\delta(x^0)\subset\Omega,\quad U(x^0)=L(x^0),
$$
for some $\delta>0$ (see the footnote on p.~\pageref{fn:loc-conv-conv}).
Representing $x^0=(x_1^0,y^0)$ with $y^0=(x_2^0,\ldots,x_d^0)\in
\R^{d-1}$ and using the stability of slopes in
Proposition~\ref{prop:Imstable}, we can then find a small $\eta>0$ and a bicone (similar to the diamond-shaped region in
dimension $d=2$)
\begin{multline*}
D=\{(x_1,y):-2\eta+4M|y-y^0|<x_1-x_1^0<-4M|y-y^0|,\\*|y-y^0|<\sigma\},\quad
\sigma:=\tfrac1{4M}\eta,
\end{multline*}
where $\partial_{x_1}U\equiv
k=\partial_{x_1}U(x_1^0-,y^0)\in \Z$. Then this implies a representation
$$
U(x_1,y)=k (x_1-x_1^0)+ u(y),\quad\text{for }(x_1,y)\in D,
$$
with
$$
u(y)=U(x_1^0-\eta,y)+k\eta\in\widetilde\L_M(\widebar{B}),
$$
where $B=B_{\sigma}^{(d-1)}(y_0)$ is a ball or radius $\sigma$ in
$\R^{d-1}$. By the inductive assumption, we have
$\widetilde\L_M(\widebar{B})=\widehat\L_M(\widebar{B})$ and
consequently $u\in \widehat\L_M(\widebar{B})$. Defining now
$$
U^*(x_1,y)=k(x-x_1^0)+u(y)\quad\text{in }
R=(x_1^0-\rho,x_1^0+\rho)\times B,
$$
we can conclude as in dimension $d=2$ that
$$
U\leq U^*\quad \text{in }B_\sigma(x^0)\subset  R,\quad U(x^0)=U^*(x^0).
$$
On the other hand, from the construction,
$U^*\in\widehat\L_M(\widebar{R})$, and thus there exists a supporting
$L(x)=m\cdot x+c_m$ with $m\in\Z^d$, $|m|\leq M$, such that $U^*\leq L$
in $B_\sigma(x^0)$ and $U^*(x^0)=L(x^0)$. But then $L$ is also locally supporting
for $U$ at $x^0$: $U\leq L$ in $B_\sigma(x^0)$ and
$U(x^0)=L(x^0)$, which completes the proof of the theorem.
\end{proof}

\noindent\emph{Step 4.} Finally, with the results from previous steps,
arguing along the lines of the
proof of Proposition~\ref{prop:env-minor}, we can extend it to higher
dimensions and complete the proof of Conjecture~\ref{conj:main}. 
\end{proof}

\section*{AI disclosure}

No AI was used for the mathematical content of the paper, including
verification. However, AI was occasionally consulted for grammar
(various free LLMs), certain \LaTeX{} constructs (various Claude
models), and help with Mathematica code for producing graphics (Claude Sonnet 4.6, Fig.~\ref{fig:concavification} only).

\end{document}